\documentclass[preprint,10pt,sort&compress]{elsarticle}
\usepackage[T1]{fontenc}
\usepackage{lmodern}
\usepackage[expansion=false]{microtype}
\usepackage{booktabs}
\usepackage{multirow}
\usepackage{amsmath}
\usepackage{tikz} 
\usetikzlibrary{calc}
\usepackage{mathrsfs} 
\usepackage{amssymb}
\usepackage{geometry}
\usepackage{longtable}
\usepackage{epstopdf}
\usepackage{color}
\usepackage{caption}
\usepackage{amsthm}
\usepackage{hyperref}
\usepackage{graphicx}
\usepackage{subcaption} 
\usepackage{float}
\usepackage{diagbox}
\usepackage[section]{placeins}
\usepackage{bm}
\usepackage{blindtext}
\usepackage{overpic}

\numberwithin{equation}{section}
\journal{...}
\newtheorem{lemma}{Lemma}

\newtheorem{theorem}{Theorem}
\newtheorem{remark}{Remark}

\usepackage{mathtools}
\newcommand{\abs}[1]{| #1 |}
\newcommand{\norm}[1]{\| #1 \|}

\newcommand{\tr}{\operatorname{tr}}

\renewcommand{\div}{\operatorname{div}}
\newcommand{\IkK}{\widetilde{I}_k^K}
\newcommand{\IkF}{\widetilde{I}_k^F}
\newcommand{\Ikh}{\widetilde{I}_k^h}
\newcommand{\JkK}{\widetilde{J}_k^K}
\newcommand{\JkF}{\widetilde{J}_k^F}
\newcommand{\Jkh}{\widetilde{J}_k^h}
\newcommand{\Gkk}{\bm G_{k \setminus k-2}^{\perp}}

\date{}
\begin{document}

\begin{frontmatter}
\title{Stabilization-free virtual element methods for the Stokes equations}

\author[addr1]{Wenhao Zhu}
\ead{zhuwenhao@gs.zzu.edu.cn}
\author[addr1]{Jikun Zhao\corref{cor1}}
\ead{jkzhao@zzu.edu.cn}
\author[addr2]{Bei Zhang}
\ead{beizhang@haut.edu.cn}
\author[addr2]{Yongbin Han}
\ead{hyb@haut.edu.cn}

\cortext[cor1]{Corresponding author.}

\address[addr1]{School of Mathematics and Statistics, Zhengzhou University, Zhengzhou 450001, PR China}
\address[addr2]{School of Mathematics and Statistics, Henan University of Technology, Zhengzhou 450001, PR China}

\begin{abstract}
	We propose a unified framework of stabilization-free virtual element methods (SFVEMs) for the Stokes equations on general polytopal meshes. This framework is built upon a computable Lagrange finite element interpolant defined on a regular simplicial subdivision of each polytope. This interpolant guarantees polynomial preservation, polynomial $\bm{L}^2$-orthogonality and norm equivalence. Consequently, the implicitly defined virtual element functions can be directly replaced by their corresponding interpolants within the discrete formulation, naturally eliminating the artificial stabilization terms required by traditional virtual element methods. Within this framework, we systematically develop both conforming and nonconforming SFVEMs of arbitrary order in two and three dimensions, where the corresponding finite element interpolants are concretely presented. Under standard mesh regularity assumptions, we derive the optimal error estimates for both the velocity and pressure approximations. Numerical experiments confirm the optimal convergence rates of the proposed SFVEMs. Besides, by solving a boundary-layer problem, we show that the SFVEM gives substantially smaller velocity errors than the standard virtual element method with dof--dof stabilization on anisotropic meshes.
\end{abstract}

\end{frontmatter}

\section{Introduction}\label{Section=1}
The virtual element method (VEM) has emerged as an effective numerical technique for the discretization of partial differential equations on general polytopal (polygonal/polyhedral) meshes; see, e.g., \cite{2013L.Beirao-BasicPrincipleVEM,2016A.Cangiani-NCVEMStokes,2016ZhaoJikun-NCVEM_plate.bending,2017L.Beirao-divergencefreeVEStokes,2019ZhaoJikun-SINUMDivFreeNCVEMforStokes,2020L.Veiga-3DStokesVEAndComplex,2021WeiHuayi-SINUMNCVEMforStokesInAnyDimensions}. 
A distinctive feature of VEM is its remarkable flexibility in both mesh design and space construction, which stems from approximation spaces defined implicitly through local problems and degrees of freedom (DoFs), rather than relying on explicit polynomial basis functions.
Consequently, the virtual element (VE) basis functions are not available in closed form and cannot be evaluated directly, even though they are well defined through local problems.

This implicit nature poses additional challenges in the construction of computable discrete schemes. 
To address this issue, VEM formulations typically rely on suitable projection operators associated with the underlying differential operators. 
For instance, in the case of second-order elliptic problems \cite{2013L.Beirao-BasicPrincipleVEM}, the usual $H^1$-projection operator $\Pi_k^K$ related to the gradient operator $\nabla$ can be computed exactly from the DoFs. 
However, the $H^1$-projection alone does not guarantee the norm equivalence on the local VE space $W_k(K)$, i.e.
\begin{equation*}
	|\Pi_k^K w_h|_{1,K} \not\eqsim |w_h|_{1,K}, \quad w_h \in W_k(K),
\end{equation*}
and therefore appropriate stabilization terms are usually introduced to ensure the coercivity and stability of the scheme on the kernel of the projection operator.
The most commonly used choice is the dof--dof stabilization \cite{2013L.Beirao-BasicPrincipleVEM, 2014L.Beirao-CodeVEM}, owing to its simplicity and ease of implementation. 
Several studies have also attempted to construct alternative stabilization forms from a mathematical perspective \cite{2023M.LorenzoCMA-TheRoleofStabilizationVEM, 2022ZhaoJikun-JSCNCVEMLinearElasticityProblem, 2022S.Bertoluzza-StabilizationNCVEM}. 
Another line of research develops stabilization strategies based on the physical properties of the problem, either through modifications of the stabilization form \cite{2024C.Fabio-CMAMEReducedBasisStabilizationAndPostProcessingVEM} or through the selection of appropriate stabilization parameters \cite{2024R.Fujimoto-CMAMEStudyofStbilizationParameterVEM}.
\emph{Although essential for ensuring the well-posedness of the VEM, stabilization terms may introduce several numerical and theoretical challenges.}
First, an improper choice of the stabilization may deteriorate the accuracy of the method or increase the condition number of the stiffness matrix \cite{2018F.Dassi-3DVEMCode, 2020B.Daniele-EigenvalueProblemVEM, 2023M.LorenzoCMA-TheRoleofStabilizationVEM}, especially for complex practical problems. 
Second, the design and rigorous analysis of suitable stabilization terms become highly nontrivial for nonlinear problems \cite{2023L.Veiga-VEM3DMHDModel}.
Third, stabilization terms may also negatively affect the performance of the method on anisotropic meshes and complicate a posteriori error estimation \cite{2022P.Antonietti-AinsotropicPosterioriVEM}.

To overcome these difficulties, stabilization-free virtual element method (SFVEM) formulations have received increasing attention in recent years, see e.g. \cite{2025S.Berrone-SFVEM2DPoisson, 2026S.Berronr-JCPPosterioriSFCEM, 2024ChenChunyu-SINUMVEMNoStabilization, 2024XuBingbing-3DSFVEMLinearElasticAnalysis, 2025XuBingbing-SFVEM3DHyperelasticProblem}. 
The most common idea in designing these SFVEM formulations is to construct a computable projection operator $\widetilde{\Pi}_k^K$ from the gradient of the VE space $W_k(K)$ onto a larger (piecewise) polynomial space $\bm P(K)$ on each polytope $K$, such that it holds the norm equivalence
\begin{equation}\label{norm}
\| \widetilde{\Pi}_k^K \nabla w_h \|_{0,K} \eqsim \| \nabla w_h \|_{0,K}, \quad
w_h \in W_k(K). 
\end{equation}
We term it the \emph{gradient projection-based strategy}. According to the construction of projection space $\bm P(K)$, there exist three ways to construct such projection operators, which are summarized as follows.
\begin{itemize}
    \item The first way is to introduce an enriched space $\bm P(K) = \mathbb P_{k-1+l}(K;\mathbb R^2)$, where the supplementary polynomial degree $l>0$ increases with the number of edges $N_K$ of the element $K$. However, this choice depends on specific Poisson-type VE spaces and is difficult to generalize to higher-order approximations. Refer to \cite{2025S.BerroneCMA-LowestSFVEMPoisson, 2022MengJian-LowestSFVEMEigenvalue, 2026MengJian-SFVEMEigenvalueAnisotropic, 2023XuBingbing-SFVEMStrainApplications}.
    
    \item The second way is to define the enriched space as $\bm P(K) = \mathbb P_{k-1}(K;\mathbb R^2) \oplus \bm D_{k,l}(K)$, where $\bm D_{k,l}(K)$ consists of divergence-free polynomials \cite{2025S.Berrone-SFVEM2DPoisson}. This method requires only standard Poisson-type VE spaces but is strictly limited to the gradient operator. 

\item The third way is to design a local $\bm H(\div)$-conforming macro finite element (FE) space $\bm P(K) = \bm M_{k-1}^{\div}(\mathcal T_K)$, defined on a regular simplicial subdivision $\mathcal T_K$ of each polytope $K$. Based on this carefully designed space, a unified framework in \cite{2024ChenChunyu-SINUMVEMNoStabilization} is provided for constructing conforming and nonconforming SFVEMs for the Poisson equation that are applicable to arbitrary spatial dimensions and polynomial degrees. 
\end{itemize}

 We note that in the first and second ways, computing the projection $\widetilde{\Pi}_k^K$ relies fundamentally on integration by parts. As a consequence, existing studies have predominantly focused on two-dimensional Poisson-type VE spaces \cite{2025S.BerroneCMA-LowestSFVEMPoisson, 2022MengJian-LowestSFVEMEigenvalue, 2025S.Berrone-SFVEM2DPoisson}, where VE functions can be explicitly evaluated on polygonal edges. Extending these ideas to three dimensions is particularly challenging, as VE functions are generally not computable on the boundaries of polyhedral elements. To date, only a few numerical studies have explored the lowest-order three-dimensional SFVEMs \cite{2024XuBingbing-3DSFVEMLinearElasticAnalysis, 2025XuBingbing-SFVEM3DHyperelasticProblem}.
 Besides, as can be seen from the foregoing introduction, the \emph{gradient projection-based strategy} is difficult to extend to the Stokes equations or other reaction-dominated problems.

Different from the projection-based strategy, an \emph{interpolation-based strategy} \cite{2026ZhaoJikun-SFVEMPoisson} has recently emerged in designing SFVEMs, where the conforming and nonconforming SFVEMs of arbitrary degree are constructed for second-order elliptic problems in two and three dimensions. Specifically, the basic idea is to design a \emph{computable} interpolation operator $\widetilde{I}_k^K$ from $W_k(K)$ into a macro Lagrange FE space defined on a simplicial subdivision $\mathcal{T}_K$ of $K$, satisfying the following \emph{norm equivalence}
\begin{equation*}
	|\widetilde{I}_k^K w_h|_{m,K} \eqsim |w_h|_{m,K}, \quad w_h \in W_k(K), \quad m=0,1.
\end{equation*}
With this norm equivalence, this approach can essentially eliminate the reliance on stabilization terms in the discretization of both the diffusion and reaction terms. 
Interpolation-based SFVEMs offer three distinct advantages. First, they avoid approximating vector-valued gradients for fundamentally scalar problems, thereby reducing the computational and analytical complexity associated with projection-based methods. Second, the FE interpolant operator $\widetilde{I}_k^K$ can be evaluated pointwise. This allows the interpolant to directly substitute the implicit virtual functions in the discrete formulation, eliminating artificial stabilization terms. Third, implementation requires only typical VEM $H^1$- and $L^2$-projections and Lagrange-type FE stiffness matrices, leaving local sub-meshing as the primary computational challenge.
\emph{While existing SFVEM schemes have been mainly developed for scalar-valued problems, their extension to vector-valued problems, such as the Stokes equations, remains an important and challenging task.}

In this paper, we use the interpolation-based strategy from \cite{2026ZhaoJikun-SFVEMPoisson} to establish a unified framework on developing SFVEMs for the Stokes equations \eqref{StokesProblem=continuous} on general polytopal meshes. In this framework, the implicitly defined VE functions are replaced by computable Lagrange FE interpolants constructed on shape-regular simplicial subdivisions of the underlying polytopes. Thus, the key ingredient is to construct the suitable interpolation operators $\widetilde I_k^K$ satisfying computability, polynomial preservation, $\bm L^2$-orthogonality with respect to $\mathbb P_{k-2}(K;\mathbb R^d)$, and norm equivalence. These properties enable the replacement of the diffusion and load terms in the discrete schemes by their interpolant counterparts, thereby eliminating artificial stabilization terms while preserving optimal approximation properties. To the best of our knowledge, this is the first work devoted to the development of SFVEMs for the Stokes equations. Our interpolation-based framework covers both conforming and nonconforming SFVEMs of arbitrary order in two and three dimensions. In the unified framework, we also derive the error estimates for both conforming and nonconforming SFVEMs.

In order to construct the FE interpolation operators $\widetilde I_k^K$ from VE space to FE space, we introduce a special FE space enriched by some bubble functions defined on each simplex in the simplicial subdivisions of polytopal elements. For conforming VEs \cite{2017L.Beirao-divergencefreeVEStokes, 2020L.Veiga-3DStokesVEAndComplex}, the bubble function space consists of some inner bubble functions in two dimensions, while in three dimensions the bubble function space contains some face bubble functions besides inner bubble functions. Then we assemble the appropriate DoFs on this special FE space in order to construct the desired FE interpolation operator. We verify that the constructed FE interpolation operator satisfies the properties mentioned above. For nonconforming VEs, the FE space is directly taken to be the one-order-higher Lagrange element space in two dimensions, while in three dimensions the FE space is enriched by some inner and face bubble functions. It is worth noting that we construct the nonconforming VE spaces by imposing some restrictions on the conforming Stokes VE spaces \cite{2017L.Beirao-divergencefreeVEStokes, 2020L.Veiga-3DStokesVEAndComplex}, ensuring that the divergence of the discrete velocity space is piecewise polynomial and consequently yielding a divergence-free velocity approximation. Another advantage of this modification is that we can construct the FE interpolation operator by mimicking the conforming case, thereby obtaining a nonconforming SFVEM scheme. The required properties of the FE interpolation operator can be verified in a manner analogous to the conforming case.

The rest of this paper is organized as follows. Section \ref{Section=2} introduces the notation, the continuous Stokes equations, the mesh assumptions, and the auxiliary FE spaces used in the subsequent construction. In Section \ref{Section=3}, we present the abstract interpolation-based SFVEM framework for the Stokes equations, formulate the required assumptions on the interpolation operators, and derive the corresponding error estimates. Section \ref{Section=4} is devoted to the construction and analysis of conforming SFVEMs in two and three dimensions. The nonconforming SFVEMs are studied in Section \ref{Section=5}. Finally, Section~\ref{Section=6} is devoted to numerical assessments: convergence rate tests, a lid-driven cavity simulation, and comparative studies against the standard conforming VEM for a boundary-layer problem. The numerical outcomes corroborate the theoretical convergence rates and demonstrate a marked advantage in the resolution of the Stokes problem on the examined anisotropic meshes.

\section{Preliminaries}\label{Section=2}
This section sets up the notation and basic tools used throughout the paper. We first introduce the Sobolev spaces, polynomial spaces, and projection operators. We then recall the weak formulation of the Stokes problem and its basic stability conditions. Finally, we describe the polytopal mesh assumptions, the associated simplicial subdivisions, and the auxiliary FE spaces used in the subsequent construction.

\subsection{Notation}
For any given bounded domain $D \subset \mathbb R^d$ with $d=2,3$ and a nonnegative integer $s$, the usual notations are used to stand for both the scalar Sobolev space $H^s(D)$ and the vector Sobolev space $H^s(D;\mathbb R^d) = H^s(D)\otimes{\mathbb R^d}$. 
These spaces are endowed with the norm $\|\cdot\|_{s,D}$ and the seminorm $|\cdot|_{s,D}$, while the notation $(\cdot,\cdot)_{D}$ is utilized to denote the usual $L^2(D)$ (or $L^2(D;\mathbb R^d)$) inner product. Let $H_0^s(D)$ be the closure of $\mathcal C_0^{\infty}(D)$ with respect to the norm $\|\cdot\|_{s,D}$, and $L_0^2(D)$ consist of all functions in $L^2(D)$ with zero mean value. 
If $D$ is $\Omega$, we will get rid of the subscript in norms and inner product. 

For a vector-valued function $\bm w=(w_i)_{1\leq i \leq d}$, the divergence and gradient are defined by
\begin{equation*}
	\div\bm w = \sum_{i=1}^{d}\frac{\partial w_i}{\partial x_i}, \qquad
	\nabla\bm w = \left( \frac{\partial w_i}{\partial x_j} \right)_{1\leq i,j \leq d}.
\end{equation*}
We introduce the space
$$\bm H(\div;D) = \{ \bm w \in L^2(D;\mathbb R^d):\, \div\bm w \in L^2(D) \},$$
and	
$$\bm H_0(\div;D)=\{ \bm w\in\bm H(\div;D):\ \tr_n \bm w=0\mbox{\, on \,}\partial D\},$$
where $\tr_n$ denotes the trace operator associated with $\bm H(\div;D)$. 

Let $\mathbb P_s(D)$ be the space of polynomials on $D$ of total degree at most $s$, and let $\mathbb P_s(D;\mathbb R^d) = \mathbb P_s(D) \otimes \mathbb R^d$ denote the corresponding vector-valued space. The space of homogeneous polynomials of degree $s$ on $D$ is denoted by $\overline{\mathbb P}_s(D)$. Throughout the paper, any polynomial space of negative degree is understood to be the trivial space. 
We introduce the polynomial space
\begin{equation*}
	\bm G_k^{\perp}(D) = 
	\begin{cases}
		\bm x^{\perp}\,\mathbb P_{k-1}(D), & d=2,\\
		\bm x \times \mathbb P_{k-1}(D;\mathbb R^3), & d=3,
	\end{cases}
\end{equation*}
where $\bm x^{\perp} = \left(-x_2, x_1\right)^{\top}$ for $d=2$.
Let $\Gkk(D)$ denote the subspace of $\bm G_k^{\perp}(D)$ consisting of polynomials that are $\bm L^2$-orthogonal to all polynomials in $\bm G_{k-2}^{\perp}(D)$.
Furthermore, let $Q_k^D$ be the $L^2$-projection onto $\mathbb P_k(D)$. For any $w \in H^1(D)$, its $H^1$-projection $\Pi_k^D w \in \mathbb P_k(D)$ is defined to be the unique solution of 
$$
\left\{
\begin{aligned}
	(\nabla \Pi_k^D w, \nabla q)_D &= (\nabla w, \nabla q)_D, \quad && q \in \mathbb P_k(D),\\
	Q^{\partial D}_0 (\Pi_k^D w) &= Q^{\partial D}_0 w.
\end{aligned}
\right.
$$
Here, $Q_0^{\partial D}$ denotes the $L^2$-projection onto $\mathbb P_0(\partial D)$.
These projections are extended componentwise to vector-valued functions $\bm w$, keeping the same notation $Q_k^D$ and $\Pi_k^D$.
We also use the symbol $C$ (or $C_1, C_2, \alpha,\beta, \dots$) to stand for a generic positive constant whose value may change from place to place but is independent of the mesh size. 
For convenience, we write $a\lesssim b$ to mean that $a\le C b$ for some constant $C$ independent of $a,b$ and the mesh size, and $a\eqsim b$ if both $a\lesssim b$ and $b\lesssim a$ hold.

\subsection{The continuous problem}
On a bounded polytopal domain $\Omega \subset \mathbb{R}^d$ with $d\in \{2,3\}$, we consider the basic Stokes equations with Dirichlet boundary conditions:
\begin{equation}\label{StokesProblem=continuous}
	\left\{\begin{aligned}
		- \Delta\bm{u} + \nabla p =\bm{f}, \quad
		&\mbox{in}\hspace{0.5em}\Omega, \\
		\div \bm{u} = 0,  \quad
		&\mbox{in}\hspace{0.5em}\Omega,\\
		\bm{u}= \bm{0},  \quad
		&\mbox{on}\hspace{0.5em}\partial\Omega,
	\end{aligned}\right.
\end{equation}
where $\bm f \in L^2(\Omega;\mathbb R^d)$ represents a given external force, $\bm u$ is the unknown velocity field and $p$ the pressure.
The corresponding weak formulation of problem \eqref{StokesProblem=continuous} reads as follows: 
find $(\bm u,p)\in H_0^1(\Omega;\mathbb R^d)\times L_0^2(\Omega)$ such that
\begin{equation}\label{StokesProblem=WeakForm}
	\left\{\begin{aligned}
		a(\bm u,\bm w)+b(\bm w,p)  &= (\bm f,\bm w), \quad
		&&\bm w\in H_0^1(\Omega;\mathbb R^d),           \\
		b(\bm u,q)  & = 0,\quad
		&& q\in L_0^2(\Omega),
	\end{aligned}\right.
\end{equation}
where the bilinear forms are defined by
$$	a(\bm u,\bm w)=(\nabla\bm u,\nabla\bm w), \quad
	b(\bm w,q)=-(\div\bm w,q), \quad
	\bm u, \bm w \in H_0^1(\Omega;\mathbb R^d),\,\,
	q \in L_0^2(\Omega).	$$
It is well known that the existence and uniqueness of the solution to problem \eqref{StokesProblem=WeakForm} are guaranteed by the following two stability conditions:  
\begin{align*}
	a(\bm w,\bm w) 
	&\geq \alpha \|\bm w\|_1^2,
	\quad\bm w\in \bm Z,       \\
	\sup_{ \bm 0 \neq \bm w \in H_0^1(\Omega;\mathbb R^d) }
	\frac{ b(\bm w,q) }{ \|\bm w\|_1  }    
	& \geq \beta \|q\|_0,
	\,\,\,\quad q \in L_0^2(\Omega),
\end{align*}
where the subspace
\[	\bm Z = \bigl\{ \bm w \in H_0^1(\Omega;\mathbb R^d):\; b(\bm w,q) = 0,\, q \in L_0^2(\Omega) \bigr\} 
= \bigl\{ \bm w \in H_0^1(\Omega;\mathbb R^d):\; \div \bm w = 0 \bigr\}.	\]

\subsection{Meshes}
Over the domain $\Omega$, let $\mathcal T_h$ be a polytopal mesh consisting of polygons for $d=2$ and polyhedra for $d=3$. For $r = 1, \dots, d$, let $\mathcal F^r(\mathcal T_h)$ denote the set of all $(d-r)$-dimensional faces of $\mathcal T_h$.
A unit normal vector $\bm n_F$ is chosen arbitrarily but fixed for each interior face $F \in \mathcal F^1(\mathcal T_h)$, and coincides with the outward normal of $\Omega$ for boundary faces. 
For an interior face $F$ shared by two polytopes $K$ and $L$, the jump of a scalar function $w$ across $F$ is defined by
$$[w]|_F = (w|_K)|_F - (w|_L)|_F,$$
where $\bm n_F$ is oriented from $K$ to $L$. 
For a boundary face $F \subset \partial \Omega$, we simply set $[w]|_F = w|_F$. 
For a vector-valued function $\bm w=(w_i)_{1\leq i \leq d}$, the jump $[\bm w]|_F$ is defined componentwise as for scalars.

For each polytope $K\in\mathcal T_h$, let $h_K$ denote its diameter and $\bm n_K$ the unit outward normal vector on $\partial K$. 
For $r=1,\ldots,d$, we denote by $\mathcal F^r(K)$ the set of all $(d-r)$-dimensional faces of the polytope $K$, and for convenience we set $\mathcal F^0(K)=K$. 
We assume that there exists a positive constant $\rho$ such that every $K \in \mathcal T_h$ is star-shaped with respect to a disc/ball of radius at least $\rho h_K$, 
and every edge $e \subset \partial K$ satisfies $|e| \ge \rho h_K$. For $d=3$, each face is also star-shaped with respect to the same parameter $\rho$. 
Under this assumption, each polytope $K$ admits a \emph{shape-regular simplicial subdivision} $\mathcal T_K$ with mesh size comparable to $h_K$. 
Specially for $d=3$, each face $F \subset K$ inherits a natural triangulation $\mathcal T_F$ from $\mathcal T_K$. In 2D, we can obtain the simplicial subdivision $\mathcal T_K$ by connecting the center of the disc and vertices of $K$. In 3D, we can also obtain the simplicial subdivision $\mathcal T_K$ by connecting the center of the ball, the center of the disc in each face and vertices of $K$.

For convenience, we assume that the edges of $K$ are preserved in the subdivision $\mathcal T_K$, i.e., no edge of $K$ is further subdivided. 
Let $\mathcal F^r(T)$ denote the set of all $(d-r)$-dimensional faces of the simplex $T$ for $r=1,\ldots,d$. For simplicity, set $\mathcal F^0(T) = T$.
Moreover, we define the global sets associated with the subdivision:
$$ \mathcal F^r(\mathcal T_K) = \bigcup_{T \in \mathcal T_K} \mathcal F^r(T), \quad r=1,\ldots,d. $$
We separate the entities into boundary and interior parts and define the corresponding sets as
$$ \mathcal F^{r,\partial}(\mathcal T_K)=\{F\in\mathcal F^r(\mathcal T_K):F\subset\partial K\}, \quad \mathcal F^{r,I}(\mathcal T_K) = \mathcal F^r(\mathcal T_K) \setminus \mathcal F^{r,\partial}(\mathcal T_K),\quad r=1,\ldots,d. $$

Consider a $d$-dimensional simplex $T \subset \mathbb R^d$ with vertices $\delta_0, \ldots, \delta_d$, and let $\lambda_0, \ldots, \lambda_d$ be the corresponding barycentric coordinates. For a multi-index $\Lambda=(\Lambda_1,\ldots,\Lambda_d)\in\mathbb N_0^d$ satisfying $\Lambda_1\le\cdots\le\Lambda_d$, we define the associated Lagrange FE space by
\begin{equation*}
	\mathbb P_k^{\Lambda}(T) = \Big\{ w \in \mathbb P_{k+\Lambda_d}(T):\ 
	w|_F\in\mathbb P_{k+\Lambda_{d-r}}(F),\ F\in \mathcal F^r(T),\ r=0,\ldots,d-1 \Big\},
\end{equation*} 
with the associated DoFs
\begin{align*}
	& w(\delta),\quad \delta\in \mathcal F^d(T), \\
	& (w,q)_F,\quad q\in\mathbb P_{k+\Lambda_{d-r}-(d-r+1)}(F),\ F\in\mathcal F^r(T),\ r=0,\ldots,d-1.
\end{align*}
Building upon this local construction, we define the corresponding continuous, piecewise vector-valued space over $\mathcal T_K$ as
\begin{equation*}
	\mathbb P_k^{\Lambda}(\mathcal T_K;\mathbb R^d) = \left\{ \bm w \in C^0(K;\mathbb R^d):\; 
	\bm w|_T \in \mathbb P_k^{\Lambda}(T;\mathbb R^d),\ T \in \mathcal T_K \right\}.
\end{equation*}

\begin{remark}\label{Remark=LambdaChoice}
	Here we use the integer $k$ and the multi-index $\Lambda$ to describe the polynomial degrees of $P_k^{\Lambda}(T;\mathbb R^d)$. Specifically for a polynomial $q\in P_k^{\Lambda}(T;\mathbb R^d)$, the restriction of $q$ on each $(d-r)$-face is just a $(k+\Lambda_{d-r})$-degree polynomial, as shown in the following table, where $r=0,1,\ldots,d-1$. Therefore, the space $P_k^{\Lambda}(T;\mathbb R^d)$ can be viewed as an enriched Lagrange FE space of degree $k$ with some additional bubbles associated with edges, faces or cells, which, together with the above DoFs, is used to construct the FE interpolation. 
	As an example, we present some choices of $\Lambda$ which lead to the interpolation FE spaces for triangles (left) and tetrahedra (right) below:
	\begin{equation*}
		\begin{array}{c|cc}
			d=2 & \text{Edges} & \text{Cell} \\ \hline
			\mathbb P_k^{(0,1)}(T) & k & k+1 \\
			\mathbb P_k^{(1,1)}(T) & k+1 & k+1
		\end{array}
		\qquad
		\begin{array}{c|ccc}
			d=3 & \text{Edges} & \text{Faces} & \text{Cell} \\ \hline
			\mathbb P_k^{(0,1,2)}(T) & k & k+1 & k+2 \\
			\mathbb P_k^{(0,2,2)}(T) & k & k+2 & k+2
		\end{array}
	\end{equation*}
	The geometric decompositions in \cite{2009Arnold-GeometricDecompositions, 2021ChenLong-GeometricDecomposition} yield the following direct sum representations of these polynomial spaces:
	\begin{align*}
		&\mathbb P_k^{(0,1)}(T) = \mathbb P_k(T)\oplus b_T\overline{\mathbb P}_{k-2}(T), \qquad
		\mathbb P_k^{(1,1)}(T) = \mathbb P_{k+1}(T), \qquad d=2,\\
		&\mathbb P_k^{(0,1,2)}(T) = \mathbb P_k(T)\oplus b_T\bigl(\overline{\mathbb P}_{k-3}(T)\oplus\overline{\mathbb P}_{k-2}(T)\bigr)\oplus\sum_{F\in\mathcal F^1(T)}b_F\overline{\mathbb P}_{k-2}(F),\quad d=3,\\
		&\mathbb P_k^{(0,2,2)}(T) = \mathbb P_k(T)\oplus b_T\bigl(\overline{\mathbb P}_{k-3}(T)\oplus\overline{\mathbb P}_{k-2}(T)\bigr)\oplus\sum_{F\in\mathcal F^1(T)}b_F\bigl(\overline{\mathbb P}_{k-2}(F)\oplus\overline{\mathbb P}_{k-1}(F)\bigr), \quad d=3.
	\end{align*}
	Here, $b_T$ denotes the standard element bubble function vanishing on $\partial T$, and $b_F$ denotes the standard face bubble function associated with $F$.
	The spaces $\mathbb P_k^{(0,1)}(T)$ and $\mathbb P_k^{(0,1,2)}(T)$ are used for conforming macro interpolation in Subsections~\ref{Subsection=C0SFVEM2D}-\ref{Subsection=C0SFVEM3D}, respectively.
	The spaces $\mathbb P_k^{(1,1)}(T)$ and $\mathbb P_k^{(0,2,2)}(T)$ are used for nonconforming macro interpolation in Subsections~\ref{Subsection=NCSFVEM2D}-\ref{Subsection=NCSFVEM3D}, respectively.
\end{remark}

\section{A unified framework for SFVEMs}\label{Section=3}
This section presents a unified abstract framework for SFVEMs. We first define the discrete spaces, the interpolation-based bilinear forms, and the resulting discrete scheme. We then establish the well-posedness of the method under standard stability assumptions and derive abstract velocity and pressure error estimates.

\subsection{The abstract discrete scheme}
To discretize the velocity field, let $\bm W_h$ be the global VE space (conforming or nonconforming) defined on the mesh $\mathcal T_h$, whose restriction to each polytope $K \in \mathcal T_h$ is the local VE space $\bm W_k(K) \subset H^1(K;\mathbb R^d)$. We make the standard assumption that the discrete broken seminorm given by
\begin{equation*}
	| \bm w_h |_{1,h} = \Big( \sum_{K \in \mathcal T_h} | \bm w_h |_{1,K}^2 \Big)^{1/2}, \quad \bm w_h \in \bm W_h,
\end{equation*}
is a well-defined norm on the space $\bm W_h$.
The pressure is approximated by the standard discontinuous piecewise polynomial space
\begin{equation*}
	Q_h = \left\{ q_h \in L_0^2(\Omega):\; q_h|_K \in \mathbb P_{k-1}(K),\; K \in \mathcal T_h \right\}.
\end{equation*}

Since the VE functions $\bm{w}_h \in \bm{W}_k(K)$ are not explicitly known inside each element, we plan to construct a macro FE space $\widetilde{\bm W}_k(\mathcal T_K)$ on a simplicial subdivision $\mathcal T_K$ of $K$ such that there exists a \textbf{computable} interpolation operator $\mathcal{I}_k^K: \bm W_k(K) \to \widetilde{\bm W}_k(\mathcal T_K)$ satisfying 
\begin{itemize}
	\item {\bf $k$-degree polynomial preservation}
	\begin{equation}\label{Assume=IkK=kPolynomial}
		\mathcal{I}_k^K \bm q = \bm q,\quad \bm q \in \mathbb P_k(K;\mathbb R^d);
	\end{equation}
	\item {\bf polynomial $\bm L^2$-orthogonality} 
	\begin{equation}\label{Assume=IkK=L2orthogonality}
		(\mathcal{I}_k^K \bm w_h,\bm q)_K = (\bm w_h,\bm q)_K,
		\quad \bm q\in\mathbb P_{k-2}(K;\mathbb R^d);
	\end{equation}
	\item {\bf norm equivalence}
	\begin{equation}\label{Assume=IkK=Norm}
		|\mathcal{I}_k^K \bm w_h|_{m,K} \eqsim |\bm w_h|_{m,K},\quad \bm w_h \in \bm W_k(K),\ m=0,1.
	\end{equation}
\end{itemize}

The continuous local bilinear forms are
\begin{equation*}
	a^K(\bm v,\bm w) = (\nabla\bm v,\nabla\bm w)_K,
	\quad
	b^K(\bm w,q) = -(\div\bm w,q)_K,
	\quad
	\bm v,\bm w \in H^1(K;\mathbb R^d),\ q\in L^2(K).
\end{equation*}

\begin{remark}\label{Remark=Computability}
	In the design of SFVEM, the VE space $\bm W_k(K)$ is the same as that used in the usual VEM with stabilization. The macro FE space $\widetilde{\bm W}_k(\mathcal T_K)$ is defined as a piecewise polynomial space $\mathbb P_k^\Lambda(\mathcal T_K;\mathbb R^d)$ with a special choice of multi-index $\Lambda$. 
	The construction of the space $\widetilde{\bm W}_k(\mathcal T_K)$ ensures that $\mathcal I_k^K$ satisfies properties~\eqref{Assume=IkK=kPolynomial}--\eqref{Assume=IkK=Norm}. From the constructions presented in the forthcoming sections, we will also see that the operator $\mathcal I_k^K$ can be exactly computed only by using the VE DoFs and computable polynomial projections.
	The spaces $\bm W_k(K)$ and $\widetilde{\bm W}_k(\mathcal T_K)$ and the interpolation operator $\mathcal I_k^K$ will be specified in Section~\ref{Section=4} for the conforming case and Section~\ref{Section=5} for the nonconforming case.
\end{remark}

With the help of the interpolation operator $\mathcal I_k^K$, the first local discrete bilinear form is defined by
\begin{equation*}
	a_h^K(\bm v_h,\bm w_h) = (\nabla\mathcal{I}_k^K\bm v_h,\nabla\mathcal{I}_k^K\bm w_h)_K,
\end{equation*}
and the second local discrete bilinear remains unchanged, i.e.
$$b_h^K(\bm w_h,q_h) =-(\div\bm w_h,q_h)_K= -(Q_{k-1}^{K}\div\bm w_h,q_h)_K,$$
where $\bm v_h,\bm w_h \in \bm W_k(K)$ and $q_h\in \mathbb P_{k-1}(K)$ are arbitrary. The operator $Q_{k-1}^K:L^2(K)\to\mathbb P_{k-1}(K)$ is the standard $L^2$-orthogonal projector. From \eqref{Assume=IkK=Norm}, we immediately have the stability
\begin{equation*}
	a_h^K(\bm w_h,\bm w_h) \eqsim |\bm w_h|_{1,K}^2, 
	\quad \bm w_h\in\bm W_k(K).
\end{equation*}
Briefly, we denote by $\nabla_h$ and $\div_h$ the discrete gradient and divergence operators, respectively. 
We also use $\mathcal I_k^h$ and $Q_{k-1}^h$ to denote the global counterparts of the local operators $\mathcal I_k^K$ and $Q_{k-1}^K$. 
These notations enable us to define the global discrete bilinear forms as follows
\begin{equation*}
	a_h(\bm v_h,\bm w_h)
	= (\nabla_h \mathcal I_k^h \bm v_h,\nabla_h \mathcal I_k^h \bm w_h),
	\quad
	b_h(\bm w_h,q_h) 
	= -(Q_{k-1}^{h}\div_h\bm w_h, q_h),
\end{equation*}
for all $\bm v_h, \bm w_h \in \bm W_h$ and $q_h \in Q_h$.

{\bf The SFVEM scheme} for problem \eqref{StokesProblem=continuous} reads: find $(\bm{u}_h,p_h)\in\bm{W}_h\times Q_h$ such that
\begin{equation}\label{StokesProblem=Discrete}
	\left\{\begin{aligned}
		a_h(\bm{u}_h,\bm{w}_h) + b_h(\bm{w}_h,{p}_h) 
		&= \langle\bm f_h,\bm w_h\rangle,\quad
		&& \bm{w}_h\in \bm{W}_h, \\
		b_h(\bm{u}_h,{q}_h) &= 0, \quad
		&& q_h\in Q_h,
	\end{aligned}\right.
\end{equation}
where $\langle \bm f_h, \bm w_h \rangle$ denotes a computable right-hand side functional. 
It follows directly from the norm equivalence \eqref{Assume=IkK=Norm} that the bilinear form $a_h(\cdot,\cdot)$ is continuous and coercive, satisfying
\begin{equation}\label{lemma=ah}
	a_h(\bm w_h,\bm w_h) \geq \alpha_* |\bm w_h|_{1,h}^2,\quad
	\bm w_h\in \bm W_h.
\end{equation}
We further suppose that the discrete space pair $\bm{W}_h \times Q_h$ satisfies a discrete inf-sup condition
\begin{equation}\label{Discrete=infsup}
	\sup_{ \bm{0}\neq\bm{w}_h\in\bm{W}_h }
	\frac{b_h(\bm{w}_h,q_h)}{\abs{\bm{w}_h}_{1,h}}
	\geq \beta_* \norm{q_h}_{0},\quad
	q_h\in Q_h.
\end{equation}

\begin{remark}
For the definition above, the discrete bilinear form $b_h(\cdot,\cdot)$ is the same as that in the usual VEMs. The VE space $\bm W_h$ used in the SFVEM is also the same as that for the conforming and nonconforming VEMs with stabilization. The discrete inf-sup condition has been proven in \cite{2017L.Beirao-divergencefreeVEStokes,2020L.Veiga-3DStokesVEAndComplex} for the conforming case with $k\geq 2$ and \cite{2016A.Cangiani-NCVEMStokes} for the nonconforming case with $k\geq 1$. Therefore, it still holds for our SFVEM.
\end{remark}

\begin{remark}
	From the definition, we know that the computation of $a_h^K(\cdot,\cdot)$ on polytope $K$ requires both the FE stiffness matrix $G_K$ on $\mathcal T_K$ and the matrix representation $I_K$ of the interpolation operator $\mathcal I_k^K$.
	Let $\{\widetilde{\bm\phi}_i\}_{i=1}^{m_K}$ be a basis of $\widetilde{\bm W}_k(\mathcal T_K)$, and let $\{\bm\phi_j\}_{j=1}^{n_K}$ be the local VE basis functions on $K$.
	The FE stiffness matrix is assembled as
		\[
		(G_K)_{ij}=\sum_{T\in\mathcal T_K}(\nabla\widetilde{\bm\phi}_i,\nabla\widetilde{\bm\phi}_j)_T.
		\]
		The local polynomial bases required for this assembly can be constructed using the geometric decomposition approach presented by Chen and Huang \cite{Chen2024}.
		Applying the interpolation conditions in Sections~\ref{Section=4} and~\ref{Section=5} to each $\bm\phi_j$ determines the columns of $I_K$ through
		\[
		\mathcal I_k^K\bm\phi_j=\sum_{i=1}^{m_K}(I_K)_{ij}\widetilde{\bm\phi}_i.
		\]
		The local stiffness matrix $A_K$ corresponding to $a_h^K(\cdot,\cdot)$ is defined by $(A_K)_{ij}=a_h^K(\bm\phi_i,\bm\phi_j)$, which is computed by
		\[
		A_K=I_K^{\mathsf T}G_KI_K.
		\]
\end{remark}

\begin{remark}
	The proposed SFVEM uses exactly the same DoFs as the standard VEM and retains the flexibility of polytopal meshes for adaptive refinement. The simplicial subdivisions are used only for local computations, with FE coefficients determined by the VE DoFs. Thus, no additional global DoFs or global connectivity for the auxiliary simplicial mesh are required. In contrast, a standard finite element method (FEM) on the subdivided mesh requires its own FE DoFs and mesh connectivity for global assembly.
\end{remark}

Under these assumptions, the SFVEM \eqref{StokesProblem=Discrete} is well-posed.
To ensure the desired properties of the discrete velocity, we impose the condition 
$$Q_{k-1}^{h}\div_h \bm W_h \subset Q_h,$$ 
yielding the following characterization of the discrete kernel space 
\begin{equation*}
	\bm Z_h := \left\{ \bm w_h \in \bm W_h :\; (\div_h \bm w_h, q_h) = 0,\, q_h \in Q_h \right\} 
	= \left\{ \bm w_h \in \bm W_h :\; Q_{k-1}^{h}\div_h \bm w_h = 0 \right\}.
\end{equation*}
Moreover, combining the discrete inf-sup condition \eqref{Discrete=infsup} with the classical analysis in \cite[Chapter~II, proof of Theorem~1.1]{1986V.Girault-FEMforNavierStokesEquations} provides the following approximation property within the discrete kernel.
\begin{lemma}\label{Lemma=ZhConsistency}
	Assuming that $\bm W_h$ and $Q_h$ satisfy \eqref{Discrete=infsup}, for all $\bm w \in \bm Z$, we have
	\begin{equation*}
		\inf_{\bm v_h\in\bm{Z}_h} \abs{\bm w - \bm v_h}_{1,h}
		\lesssim \inf_{\bm w_h\in\bm W_h} \abs{\bm w - \bm w_h}_{1,h}.
	\end{equation*}
\end{lemma}

\subsection{Error estimates}
\label{Section=3plus4}
We begin by recalling a standard approximation result for piecewise polynomials \cite{2017S.Brenner-SomeEstimatesForVEM}.
\begin{lemma}\label{Lemma=UPlusUpi}
	For every function $\bm{w}\in{H}^s(\Omega;\mathbb{R}^d)$ with $0 \leq m \leq s \leq k+1$, there exists a piecewise polynomial $\bm w_\pi$ of degree $k$ such that 
	\begin{equation}\label{Lemma=u+pi}
		\|\bm w - \bm w_\pi \|_{m,K} \lesssim h_K^{s-m}\abs{\bm{w}}_{s,K},\quad
		K \in \mathcal{T}_h.
	\end{equation}
\end{lemma}	

Next, we assume the following interpolation estimates hold.
\begin{lemma}\label{lemma=interpolation}
	Let $K \in \mathcal{T}_h$ and $\bm{w}\in{H}^s(K;\mathbb{R}^d)$ with $1\leq s\leq k+1$. Then there exists $\bm{w}_I \in \bm{W}_h$ such that
	\begin{equation*}
		\norm{\bm{w}-\bm{w}_{I}}_{m,K}
		\lesssim h_K^{s-m} |\bm{w}|_{s,K},
		\quad
		m=0,1.
	\end{equation*}
\end{lemma}

To state the error estimates for the SFVEM scheme \eqref{StokesProblem=Discrete}, we extend $b_h$ to $\bm W_h\times L^2(\Omega)$ by $b_h(\bm w_h,q):=-(Q_{k-1}^h\div_h\bm w_h,q)$.
\begin{theorem}\label{Theorem=abstractVEM}
	Let $(\bm u,p)\in
	\left( H_0^1(\Omega;\mathbb R^d)\cap H^{k+1}(\Omega;\mathbb R^d) \right)
	\times  \left( L_0^2(\Omega)\cap H^{k}(\Omega) \right)$ and let $(\bm u_h,p_h) \in \bm{W}_h \times Q_h$ be the solutions to \eqref{StokesProblem=continuous} and \eqref{StokesProblem=Discrete}, respectively. Then it holds that
	\begin{align}
		\abs{\bm{u}-\bm{u}_h}_{1,h}
		&\lesssim  h^k|\bm{u}|_{k+1} + N_h^1, 
		\label{Error=Velocity}\\
		\norm{p - p_h}_0
		&\lesssim h^k|\bm{u}|_{k+1} + h^k\abs{p}_{k} + N_h^2, 
		\label{Error=Pressure}
	\end{align}
	where the consistency error terms are defined by
	\begin{equation*}
		N_h^1 := \sup_{\bm 0 \neq \bm v_h \in \bm Z_h} 
		\frac{(\nabla_h\bm{u},\nabla_h \mathcal I_k^h \bm v_h)
			+ b_h(\bm v_h,p) -\langle\bm f_h,\bm v_h\rangle}{|\bm v_h|_{1,h}},
	\end{equation*}
	\begin{equation*}
		N_h^2 := \sup_{\bm 0\neq\bm w_h \in \bm W_h} 
		\frac{(\nabla_h\bm{u},\nabla_h \mathcal I_k^h \bm w_h)
			+ b_h(\bm w_h,p) -\langle\bm f_h,\bm w_h\rangle}{|\bm w_h|_{1,h}}.
	\end{equation*}
\end{theorem}
\begin{proof}
	Let $\bm v_h\in\bm Z_h$ be arbitrary and define $\bm\eta_h:=\bm v_h-\bm u_h\in\bm Z_h$, so that $Q_{k-1}^h\div_h\bm\eta_h=0$ and hence the definition of $b_h(\cdot,\cdot)$ gives
	$$b_h(\bm\eta_h,p_h)=b_h(\bm\eta_h,p)=0.$$
	 Using the coercivity \eqref{lemma=ah} of $a_h(\cdot,\cdot)$ and the $k$-degree polynomial preserving property \eqref{Assume=IkK=kPolynomial} of $\mathcal I_k^K$, we obtain
	\begin{align}
		&{\,\,}\alpha_{*} | \bm{\eta}_h |_{1,h}^2
		\leq  a_h( \bm{\eta}_h, \bm{\eta}_h )  
		= a_h( \bm v_h, \bm \eta_h ) - a_h(\bm u_h, \bm \eta_h )
		\nonumber\\ 
		&=  \sum_{K\in\mathcal T_h}\Big(
		a_h^K(\bm v_h-\bm u_{\pi},\bm{\eta}_h)
		+ a^K(\bm u_{\pi},\mathcal I_k^K\bm{\eta}_h)  \Big)
		+ b_h(\bm \eta_h,p)
		-\langle\bm f_h,\bm \eta_h\rangle
		\nonumber\\
		& = \sum_{K\in\mathcal{T}_h}\Big(
		a_h^K(\bm{v}_h-\bm{u}_{\pi},\bm{\eta}_h)
		+ a^K(\bm{u}_{\pi}-\bm{u},\mathcal I_k^K\bm{\eta}_h) \Big)   
		+ \sum_{K\in\mathcal{T}_h} a^K(\bm{u},\mathcal I_k^K\bm{\eta}_h)
		+ b_h(\bm \eta_h,p)
		-\langle\bm f_h,\bm \eta_h\rangle  ,
		\label{Theorem=main}
	\end{align}
	where $\bm{u}_{\pi}$ is a piecewise polynomial of degree $k$ approximating $\bm{u}$ and satisfying \eqref{Lemma=u+pi}. Applying the norm equivalence \eqref{Assume=IkK=Norm}, we obtain
	\begin{equation*}
		\sum_{K\in\mathcal{T}_h} \Big(
		a_h^K(\bm{v}_h-\bm{u}_{\pi},\bm{\eta}_h)
		+ a^K(\bm{u}_{\pi}-\bm{u},\mathcal I_k^K\bm{\eta}_h) \Big)
		\lesssim   
		\Big( |\bm{v}_h-\bm{u}_{\pi}|_{1,h} + |\bm{u}_{\pi}-\bm{u}|_{1,h} \Big)  |\bm{\eta}_h|_{1,h}.
	\end{equation*}
	Hence,
	\begin{equation*}
	|\bm \eta_h|_{1,h} 
	\lesssim |\bm v_h - \bm u_{\pi}|_{1,h} + |\bm u_{\pi}-\bm u|_{1,h} +  N_h^1.
	\end{equation*}
	Applying the triangle inequality and Lemma \ref{Lemma=UPlusUpi}, we deduce
	\begin{equation*}
	|\bm u - \bm u_h|_{1,h} 
	\lesssim \inf_{\bm v_h \in \bm Z_h} |\bm u - \bm v_h|_{1,h}
	+ h^k|\bm u|_{k+1} + N_h^1.
	\end{equation*}
	Lemmas \ref{Lemma=ZhConsistency} and \ref{lemma=interpolation} then yield the velocity error estimate \eqref{Error=Velocity}.
	
	We now turn to the pressure error estimate. For any $\bm{w}_h \in \bm{W}_h$, note that
	\begin{equation*}
		b_h(\bm w_h,Q_{k-1}^{h} p) = b_h(\bm{w}_h,p),
	\end{equation*}
	and by an argument similar to \eqref{Theorem=main}, we have
	\begin{align}
		&{\,\,} b_h(\bm{w}_h, Q_{k-1}^{h}p) - b_h(\bm{w}_h, p_h)
		= b_h(\bm{w}_h, p )
		+  a_h(\bm{u}_h,\bm{w}_h)  - \langle\bm f_h,\bm{w}_h\rangle 
		\nonumber \\
		&= 
		\sum_{K\in\mathcal{T}_h} \Big( a_h^K(\bm{u}_h-\bm{u}_{\pi},\bm{w}_h)
		- a^K(\bm{u}-\bm{u}_{\pi},\mathcal I_k^K\bm{w}_h) \Big)
		+ \sum_{K\in\mathcal{T}_h} a^K(\bm{u},\mathcal I_k^K \bm w_h)
		+ b_h(\bm{w}_h, p) - \langle\bm f_h,\bm{w}_h\rangle.
		\label{Proof=ph=main}
	\end{align}
	The norm equivalence \eqref{Assume=IkK=Norm} implies
	\begin{equation}\label{Proof=ph=1}
		\sum_{K\in\mathcal{T}_h} a_h^K(\bm{u}_h-\bm{u}_{\pi},\bm{w}_h)
		- \sum_{K\in\mathcal{T}_h} a^K(\bm{u}-\bm{u}_{\pi},\mathcal I_k^K\bm{w}_h)
		\lesssim 
		\left( \abs{\bm{u}-\bm{u}_h}_{1,h} + \abs{\bm{u}-\bm{u}_{\pi}}_{1,h}
		\right) \abs{\bm{w}_h}_{1,h} .
	\end{equation}
	Combining \eqref{Proof=ph=main}--\eqref{Proof=ph=1} with Lemma \ref{Lemma=UPlusUpi} yields
	\begin{equation*}
		b_h(\bm{w}_h,Q_{k-1}^{h}p)-b_h(\bm{w}_h, p_h)
		\lesssim \left( |\bm u - \bm u_h|_{1,h} + h^k |\bm{u}|_{k+1} + N_h^2 \right) |\bm w_h|_{1,h} .
	\end{equation*}
	By the discrete inf-sup condition \eqref{Discrete=infsup}, it follows that
	\begin{equation*}
		\norm{Q_{k-1}^{h} p - p_h}_0
		\leq  \frac{1}{\beta_*}  \sup_{\bm{0}\neq\bm{w}_h\in\bm{W}_h}
		\frac{b_h(\bm{w}_h,Q_{k-1}^{h}p)-b_h(\bm{w}_h, p_h)}{\abs{\bm{w}_h}_{1,h}}
		\lesssim |\bm u - \bm u_h|_{1,h} + h^k |\bm u|_{k+1} + N_h^2.
	\end{equation*}
	Thus, \eqref{Error=Pressure} follows from the triangle inequality and the velocity error estimate \eqref{Error=Velocity}. The proof is complete.
\end{proof}

\section{The conforming SFVEM}\label{Section=4}
This section develops the conforming SFVEM within the abstract framework introduced above. We first introduce the conforming Stokes VE space and construct the corresponding interpolation operators in two and three dimensions. These operators are then shown to satisfy the key properties required by the abstract framework, leading to the resulting error estimates.

\subsection{Virtual elements}
To construct the conforming Stokes VE space uniformly for the spatial dimension $d \in \{2,3\}$, we first specify the local boundary space $\mathbb B_k(F)$ on a generic $(d-1)$-dimensional facet $F \in \mathcal F^1(K)$. In the two-dimensional case where $K$ is a polygon, the facet $F$ is an edge, and the boundary space reduces to the standard polynomial space
\begin{equation*}
	\mathbb B_k(F) = \mathbb P_k(F), \quad d = 2.
\end{equation*}
In the three-dimensional case where $K$ is a polyhedron, $F$ represents a polygonal face of $K$, and $\mathbb B_k(F)$ takes the form of the Poisson-type VE space 
\begin{align*}
	\mathbb B_k(F) = \Big\{ w\in H^1(F):\ 
	&\Delta_F w \in \mathbb P_{k+1}(F),\ 
	w|_e \in \mathbb P_k(e),\ e \in \mathcal F^1(F),\ 
	\nonumber\\
	&(w-\Pi_k^F w,q)_F = 0,\ 
	q\in\overline{\mathbb P}_{k+1}(F)\oplus\overline{\mathbb P}_{k}(F) \oplus \overline{\mathbb P}_{k-1}(F)
	\Big\}, \quad d = 3.
\end{align*}
With the facet space established, we define the unified conforming Stokes VE space $(k \geq 2)$ on the polytope $K$ for $d \in \{2,3\}$ as defined in \cite{2017L.Beirao-divergencefreeVEStokes, 2020L.Veiga-3DStokesVEAndComplex}
\begin{align}\label{Define=CVE}
	\bm W_k^{\mathrm{c}}(K) = \Big\{ & \bm w\in H^1(K;\mathbb R^d):\ 
	\bm w|_F\in \mathbb B_k(F;\mathbb R^d),\ F\in\mathcal F^1(K),\
	-\Delta\bm w - \nabla s\in \bm G_k^{\perp}(K),\ 
	s\in L_0^2(K), \nonumber\\
	& \bm w |_{\mathcal S_K} \in H^1(\mathcal S_K;\mathbb{R}^d),\, \div\bm w\in \mathbb{P}_{k-1}(K),\ 
	(\bm w-\Pi_k^K\bm w, \bm g)_K = 0,\ 
	\bm g\in\Gkk(K)\Big\},
\end{align}
where $\mathcal S_K$ denotes the skeleton of the polytope $K$.
The associated DoFs for this unified space are given by
\begin{align*}
	&\bm w(\delta), \quad \delta \in \mathcal F^d(K), \\
	& (\bm w,\bm q)_F, \quad \bm q \in \mathbb P_{k-2}(F;\mathbb R^d), \quad F \in \mathcal F^r(K), \quad r = 0, \ldots, d-1.
\end{align*}
These DoFs guarantee the exact computability of the associated $\bm H^1$- and $\bm L^2$-projection operators. The following lemma holds for both $d=2$ and $d=3$ \cite{2023MengJian-StokesLikeVEProperty}.
\begin{lemma}\label{Lemma=Norm=CVEqkPlusS}
	For any $\bm w_h \in \bm W_k^{\mathrm{c}}(K)$, there exist unique $\bm q_k^{\perp} \in \bm G_k^{\perp}(K)$ and $s \in L_0^2(K)$ such that
	\begin{equation*}
		-\Delta\bm w_h = \bm q_k^{\perp} + \nabla s,
	\end{equation*} 
	and
	\begin{equation*}
		h_K \|\bm q_k^{\perp}\|_{0,K} + \|s\|_{0,K} \lesssim |\bm w_h|_{1,K}.
	\end{equation*}
\end{lemma}

\subsection{Interpolation in the two-dimensional case}\label{Subsection=C0SFVEM2D}
On the subdivision $\mathcal T_K$, we introduce a macro Lagrange FE space 
$\mathbb P_k^{\Lambda}(\mathcal T_K;\mathbb R^2)$ with $\Lambda=(0,1)$. 
For any $\bm w_h \in \bm W_k^{\mathrm{c}}(K)$, we define the interpolation $\IkK:\bm W_k^{\mathrm{c}}(K) \to \mathbb P_k^{\Lambda}(\mathcal T_K;\mathbb R^2)$ by requiring $\IkK\bm w_h$ to satisfy
\begin{align}
	&\IkK\bm w_h(\delta) = \bm w_h(\delta),\quad
	\delta\in\mathcal F^{d,\partial} (\mathcal T_K), 
	\label{DoF=CFE2DInt=VertPar}\\
	&\IkK\bm w_h(\delta) = \Pi_k^K\bm w_h(\delta),\quad
	\delta\in\mathcal F^{d,I}(\mathcal T_K),
	\label{DoF=CFE2DInt=VertInt}\\
	&(\IkK\bm w_h-\bm w_h,\bm q)_e = 0,\quad 
	\bm q\in\mathbb P_{k-2}(e;\mathbb R^2),\ e\in\mathcal F^{1,\partial}(\mathcal T_K),
	\label{DoF=CFE2DInt=EdgePar}\\
	&(\IkK\bm w_h-\Pi_k^K\bm w_h, \bm q)_e=0,\quad 
	\bm q\in\mathbb P_{k-2}(e;\mathbb R^2),\ e\in\mathcal F^{1,I}(\mathcal T_K),
	\label{DoF=CFE2DInt=EdgeInt}\\
	&(\IkK\bm w_h-Q_k^K\bm w_h,\bm q)_T=0,\quad 
	\bm q\in\mathbb P_{k-2}(T;\mathbb R^2),\ T\in\mathcal T_K.
	\label{DoF=CFE2DInt=Face}
\end{align}

It is straightforward to verify that the operator $\IkK$ is computable and satisfies both the $k$-degree polynomial preservation \eqref{Assume=IkK=kPolynomial} and the polynomial $\bm L^2$-orthogonality \eqref{Assume=IkK=L2orthogonality}. Before establishing the norm equivalence \eqref{Assume=IkK=Norm}, we first present some fundamental properties of the two-dimensional interpolation operator $\IkK$.

In this setting, the preservation of the boundary structure 
$\mathcal F^{1,\partial}(\mathcal T_K) = \mathcal F^{1}(K)$ enables additional properties. 
In particular, the definition of the VE space \eqref{Define=CVE} guarantees the boundary identity
\begin{equation}\label{Property=CVE2D=Boundary}
	\bm w_h |_{\partial K} = \IkK\bm w_h|_{\partial K}.
\end{equation}
Furthermore, applying integration by parts alongside \eqref{Property=CVE2D=Boundary} and \eqref{Assume=IkK=L2orthogonality} yields
\begin{equation}\label{Property=CVE2D=Div}
	(\div\bm w_h, q)_K 
	= (\IkK\bm w_h \cdot \bm n_K,q)_{\partial K}
	- (\IkK\bm w_h, \nabla q)_K 
	= (\div\IkK\bm w_h, q)_K,\quad 
	q\in\mathbb P_{k-1}(K).
\end{equation}
Following a similar argument, for any function $\bm q\in\mathbb P_k(K;\mathbb R^2)$, we deduce
\begin{equation*}
	(\nabla \bm w_h, \nabla \bm q)_K 
	= (\IkK\bm w_h, \tfrac{\partial\bm q}{\partial\bm n_K})_{\partial K}
	- (\IkK\bm w_h,\Delta\bm q)_K
	= (\nabla \IkK\bm w_h, \nabla\bm q)_K,
\end{equation*}
which, together with the definition of $\Pi_{k}^{K}$, implies
\begin{equation}\label{Property=CVE2D=PikK}
	\Pi_k^K \bm w_h = \Pi_k^K \IkK\bm w_h.
\end{equation}

Let $\#\mathcal F^d(K)$ denote the number of vertices of $K$ and set
$$P_0^K \bm w_h = \frac{1}{\#\mathcal F^d(K)}\sum_{\delta\in\mathcal F^d(K)} \bm w_h(\delta), \quad \bm w_h \in \bm W_k^{\mathrm{c}}(K).$$
The trace and inverse inequalities for VE functions imply
\begin{equation}\label{Property=Norm=P0K}
	\|P_0^K \bm w_h\|_{0,K} 
	\lesssim \|\bm w_h\|_{0,K}.
\end{equation}
Consequently, combining these inequalities with standard FE interpolation theory yields the norm equivalence \eqref{Assume=IkK=Norm}.
\begin{lemma}\label{Lemma=NormEquivalenceCVE2D}
	For given $\bm w_h \in\bm W_k^{\mathrm{c}}(K)$, it holds the norm equivalence
	\begin{equation*}
		|\bm w_h|_{m,K} \eqsim |\IkK \bm w_h|_{m,K},
		\quad	m = 0,1.
	\end{equation*}
\end{lemma}
\begin{proof}
	The upper bound
	\begin{equation*}
		|\IkK \bm w_h|_{m,K} \lesssim |\bm w_h|_{m,K}, \quad m = 0,1,
	\end{equation*}
	follows from standard arguments (see \cite{2026ZhaoJikun-SFVEMPoisson}). 
	It remains to prove the lower bound
	\begin{equation*}
		|\bm w_h|_{m,K} \lesssim |\IkK \bm w_h|_{m,K}, \quad m = 0,1.
	\end{equation*}
	
	We first consider the case $m=1$. Using the decomposition
	\begin{equation*}
		-\Delta\bm w_h = \bm q_k^{\perp} + \nabla{s}, \quad
		\bm q_k^{\perp} \in\bm G_k^{\perp}(K),\ s\in L_0^2(K),
	\end{equation*} 
	and the boundary property \eqref{Property=CVE2D=Boundary}, we obtain
	\begin{align}
		|\bm w_h|_{1,K}^2 
		&= (\nabla (\bm w_h - \IkK\bm w_h), \nabla\bm w_h)_K 
		+ (\nabla \IkK\bm w_h, \nabla\bm w_h)_K
		\nonumber\\
		&= \langle \bm w_h - \IkK\bm w_h,-\Delta\bm w_h \rangle_K 
		+ (\nabla \IkK\bm w_h, \nabla\bm w_h)_K
		\nonumber\\
		&= (\bm w_h - \IkK\bm w_h,\bm q_k^{\perp})_K 
		+ \langle\bm w_h - \IkK\bm w_h,\nabla s\rangle_K
		+ (\nabla\IkK\bm w_h,\nabla\bm w_h)_K.
		\label{Proof=Norm=CVE2Dmain}
	\end{align}
	Here $\langle\cdot,\cdot\rangle_K$ denotes the duality pairing between $H_0^1(K;\mathbb R^2)$ and $H^{-1}(K;\mathbb R^2)$.
	We further decompose
	\begin{equation*}
		\bm q_k^{\perp} = \bm q_{k-2}^{\perp} + \widetilde{\bm q},\quad 
		\bm q_{k-2}^{\perp} \in \bm G_{k-2}^{\perp}(K),\,
		\widetilde{\bm q} \in \Gkk(K),
	\end{equation*}
	with $\|\widetilde{\bm q}\|_{0,K}\lesssim\|\bm q_k^{\perp}\|_{0,K}$.
	It follows from \eqref{Assume=IkK=L2orthogonality}, \eqref{Property=CVE2D=PikK} and Lemma \ref{Lemma=Norm=CVEqkPlusS} that
	\begin{equation}\label{Proof=Norm=CVE2DPart1}
		(\bm w_h-\IkK\bm w_h,\bm q_k^{\perp})_K
		= (\Pi_k^{K}\bm w_h - \IkK\bm w_h,\widetilde{\bm q})_K
		= (\Pi_k^{K}\IkK\bm w_h - \IkK\bm w_h,\widetilde{\bm q})_K
		\lesssim |\IkK\bm w_h|_{1,K} |\bm w_h|_{1,K}.
	\end{equation}
	Moreover, since $\div\bm w_h \in \mathbb P_{k-1}(K)$, it follows from \eqref{Property=CVE2D=Div} that
	\[
	\|\div\bm w_h\|_{0,K} \le \|\div\IkK\bm w_h\|_{0,K}.
	\]
	Then, using again \eqref{Property=CVE2D=Boundary} and Lemma \ref{Lemma=Norm=CVEqkPlusS}, we derive
	\begin{equation}\label{Proof=Norm=CVE2DPart2}
		\langle \bm w_h - \IkK\bm w_h,\nabla s \rangle_K
		= - (\div\bm w_h - \div \IkK\bm w_h, s)_K
		\leq 2\|\div \IkK\bm w_h\|_{0,K} \|s\|_{0,K}
		\lesssim |\IkK\bm w_h|_{1,K} |\bm w_h|_{1,K}.
	\end{equation}
	Combining \eqref{Proof=Norm=CVE2Dmain}--\eqref{Proof=Norm=CVE2DPart2}, we obtain the desired estimate for $m=1$.
	
	For the case $m=0$, we observe that
	\begin{equation}\label{Property=P0K2IkK}
		P_0^K\bm w_h = P_0^K \IkK\bm w_h,
	\end{equation}
	which, together with the upper bound \eqref{Property=Norm=P0K} and the inverse inequality for polynomials, yields
	\begin{equation*}
		\|\bm w_h\|_{0,K} 
		\lesssim \|\bm w_h - P_0^K\bm w_h\|_{0,K} + \|P_0^K\IkK\bm w_h\|_{0,K}
		\lesssim h_K|\IkK\bm w_h|_{1,K} + \|\IkK\bm w_h\|_{0,K}
		\lesssim \|\IkK\bm w_h\|_{0,K}.
	\end{equation*}
\end{proof}

\subsection{Interpolation in the three-dimensional case}\label{Subsection=C0SFVEM3D}
In contrast with the two-dimensional case, the boundary structure is generally not preserved in three dimensions, namely $\mathcal F^{1,\partial}(\mathcal T_K) \neq \mathcal F^{1}(K)$. Consequently, special attention is required when handling element boundaries. For any $\bm w_h \in \bm W_k^{\mathrm{c}}(K)$ and any face $F \in \mathcal F^1(K)$, it holds that $\bm w_h|_F \in \mathbb B_k(F;\mathbb R^3)$.
Let $\widetilde{I}_k^{\partial K}$ be the boundary interpolation operator whose restriction to each facet $F \in \mathcal F^1(K)$ is given by $\widetilde{I}_k^{\partial K}|_F =\widetilde I_k^F$. Following the same construction as in the two-dimensional case, the operator $\widetilde I_k^F$ maps the boundary VE space $\mathbb B_k(F;\mathbb R^3)$ into $\mathbb P_k^{\Lambda}(\mathcal T_F;\mathbb R^3)$ with $\Lambda = (0,1)$, such that
\begin{align}
	&\IkF \bm w_h(\delta) = \bm w_h(\delta),\quad
	\delta\in\mathcal F^{2,\partial}(\mathcal T_F), 
	\label{DoF=CFE3DInt=VertPar} \\
	&\IkF \bm w_h(\delta)=\Pi_{k}^{F}\bm w_h(\delta),\quad
	\delta\in\mathcal F^{2,I}(\mathcal T_F),
	\label{DoF=CFE3DInt=VertIntFace}\\
	& (\IkF \bm w_h - \bm w_h, \bm q)_e = 0,\quad 
	\bm q\in\mathbb P_{k-2}(e;\mathbb R^3),\  e\in\mathcal F^{1,\partial}(\mathcal T_F),
	\label{DoF=CFE3DInt=EdgePar}\\
	& (\IkF \bm w_h - \Pi_{k}^{F}\bm w_h, \bm q)_e=0,\quad \bm q\in\mathbb P_{k-2}(e;\mathbb R^3),\  e\in\mathcal F^{1,I}(\mathcal T_F),
	\label{DoF=CFE3DInt=EdgeIntFace}\\
	&(\IkF\bm w_h-Q_k^F\bm w_h,\bm q)_\tau=0,\quad \bm q\in\mathbb P_{k-2}(\tau;\mathbb R^3),\ \tau\in\mathcal T_F.
	\label{DoF=CFE3DInt=FacePar}
\end{align}
Following the argument in \cite{2026ZhaoJikun-SFVEMPoisson}, we obtain
\begin{equation}\label{Property=CVE3D=Boundary}
	|\bm w_h|_{m,F} \eqsim |\IkF \bm w_h|_{m,F}, \quad m = 0,1.
\end{equation}

On the subdivision $\mathcal T_K$, we define the macro Lagrange FE space $\mathbb P_k^{\Lambda}(\mathcal T_K;\mathbb R^3)$ with $\Lambda = (0,1,2)$. The interpolation operator $\IkK : \bm W_k^{\mathrm{c}}(K) \to \mathbb P_k^{\Lambda}(\mathcal T_K;\mathbb R^3)$ is defined by
\begin{align}
	&(\IkK \bm w_h) |_{F} = \IkF(\bm w_h|_F),\quad F\in \mathcal F^{1}(K),
	\label{DoF=CFE3DInt=Boundary}\\
	&\IkK \bm w_h(\delta)=\Pi_k^K \bm w_h(\delta),\quad\delta\in\mathcal F^{d,I} (\mathcal T_K),
	\label{DoF=CFE3DInt=VertIntCell}\\
	& (\IkK \bm w_h - \Pi_k^K \bm w_h, \bm q)_{F} = 0,\quad \bm q\in\mathbb P_{k-2}(F;\mathbb R^3),\  F\in\mathcal F^{r,I}( \mathcal T_K),\ r=1,2,
	\label{DoF=CFE3DInt=FaceIntCell}\\
	& (\IkK \bm w_h - Q_k^K \bm w_h, \bm q)_T=0,\quad \bm q\in\mathbb P_{k-2}(T;\mathbb R^3),\ T\in\mathcal T_K.
	\label{DoF=CFE3DInt=Cell}
\end{align}

The operator $\IkK$ is computable and satisfies both the $k$-degree polynomial preservation \eqref{Assume=IkK=kPolynomial} and the polynomial $\bm L^2$-orthogonality \eqref{Assume=IkK=L2orthogonality}.
However, the boundary information is not fully preserved, i.e.,
$\bm w_h|_{\partial K} \neq \IkK\bm w_h|_{\partial K}$, 
since $\bm w_h|_{\partial K}$ is a VE function whereas $\IkK\bm w_h|_{\partial K}$ is a piecewise polynomial.
Consequently, the two-dimensional properties \eqref{Property=CVE2D=Div} and \eqref{Property=CVE2D=PikK} do not extend to the three-dimensional setting.
Nevertheless, the construction of $\IkK$ allows one to derive estimates for the projection $\Pi_k^K \bm w_h$ and the divergence $\div \bm w_h$. 
A key property in the subsequent analysis is
\begin{equation*}
	(\widetilde I_k^K \bm w_h)|_F = \widetilde I_k^F(\bm w_h|_F), \quad F \in \mathcal F^1(K),
\end{equation*}
which, together with the trace and inverse inequalities, leads to
\begin{equation}\label{Property=CVE3D=BoundaryToPoly}
	|\bm w_h|_{1,\partial K} \lesssim |\widetilde I_k^{\partial K} \bm w_h|_{1,\partial K} 
	\lesssim h_K^{-\frac{1}{2}} |\widetilde I_k^K \bm w_h|_{1,K}.
\end{equation}

Let $P_0^K \bm w_h$ continue to denote the average of $\bm w_h$ over all vertices of $K$, and then the relations \eqref{Property=P0K2IkK} and \eqref{Property=Norm=P0K} hold similarly to the two-dimensional case.
The following lemma gives corresponding upper bounds for the projection and the divergence.
\begin{lemma}
	For any $\bm w_h \in \bm W_k^{\mathrm{c}}(K)$, it holds that
	\begin{align}
		|\Pi_k^K \bm w_h|_{m,K} &\lesssim |\IkK \bm w_h|_{m,K}, \quad m=0,1, \label{Property=CVE3D=PikK} \\
		\|\div \bm w_h \|_{0,K} &\lesssim |\IkK \bm w_h|_{1,K}. \label{Property=CVE3D=Div}
	\end{align}
\end{lemma}
\begin{proof}
	Using the definition of $\Pi_k^K$, together with \eqref{Assume=IkK=L2orthogonality} and \eqref{Property=CVE3D=Boundary}, we first provide an estimate for the $\bm H^1$-projection
	\begin{align*}
		|\Pi_k^K\bm w_h|_{1,K}^2
		&= (\nabla(\bm w_h - P_0^K\bm w_h),\nabla\Pi_k^K\bm w_h)_K
		\nonumber \\
		&= (\bm w_h - P_0^K\bm w_h,\tfrac{\partial\Pi_k^K\bm w_h}{\partial\bm n_K})_{\partial K}
		- (\IkK\bm w_h - P_0^K\IkK\bm w_h,\Delta\Pi_k^K\bm w_h)_K
		\nonumber \\
		&\lesssim \|\IkK\bm w_h - P_0^K\IkK\bm w_h\|_{0,\partial K} |\Pi_k^K\bm w_h|_{1,\partial K}
		- (\IkK\bm w_h - P_0^K\IkK\bm w_h,\Delta\Pi_k^K\bm w_h)_K
		\nonumber \\
		&\lesssim (h_K^{-1}\|\IkK\bm w_h-P_0^K\IkK\bm w_h\|_{0,K}+ |\IkK\bm w_h|_{1,K}) |\Pi_k^K\bm w_h|_{1,K}
		+ |\IkK\bm w_h|_{1,K} |\Pi_k^K\bm w_h|_{1,K}
		\nonumber \\
		&\lesssim |\IkK\bm w_h|_{1,K} |\Pi_k^K\bm w_h|_{1,K},
	\end{align*}
	which gives the estimate \eqref{Property=CVE3D=PikK} for $m=1$.
	For the $L^2$ norm, recalling that $Q_0^{\partial K}\bm w_h = Q_0^{\partial K}\Pi_k^K\bm w_h$, we have
	\begin{align*}
		\|\Pi_k^K\bm w_h\|_{0,K}
		&\leq \|\Pi_k^K\bm w_h - Q_0^{\partial K}\bm w_h\|_{0,K} + \|Q_0^{\partial K}\bm w_h\|_{0,K}
		\nonumber \\
		&\lesssim \|\Pi_k^K\bm w_h - Q_0^{\partial K}\Pi_k^K\bm w_h\|_{0,K} + h_K^{\frac{1}{2}}\|Q_0^{\partial K}\bm w_h\|_{0,\partial K}
		\nonumber \\
		&\lesssim h_K |\Pi_k^K\bm w_h |_{1,K} + h_K^{\frac{1}{2}}\|\IkK\bm w_h\|_{0,\partial K}
		\nonumber \\
		&\lesssim \|\IkK\bm w_h \|_{0,K}.
	\end{align*}
	
	We now turn to the estimate of the divergence.
	By integration by parts and \eqref{Assume=IkK=L2orthogonality}, we have
	\begin{align}
		\|\div\bm w_h\|_{0,K}^2
		&= (\bm w_h \cdot \bm n_K,\div\bm w_h)_{\partial K} 
		- (\bm w_h,\nabla\div\bm w_h)_K
		\nonumber \\
		&= (\bm w_h \cdot \bm n_K,\div\bm w_h)_{\partial K} 
		- (\IkK\bm w_h,\nabla\div\bm w_h)_K
		\nonumber \\
		&= (\bm w_h - \IkK\bm w_h,\bm n_K \div\bm w_h)_{\partial K} 
		+ (\div\IkK\bm w_h,\div\bm w_h)_K.
		\label{Proof=CVE3D=DivNorm=Main}
	\end{align}
	Using the upper bound for $\widetilde{I}_k^{\partial K}$ in \eqref{Property=CVE3D=Boundary} and property \eqref{Property=CVE3D=BoundaryToPoly}, we obtain
	\begin{align*}
		(\bm w_h - \IkK\bm w_h,\bm n_K \div\bm w_h)_{\partial K} 
		&\leq \|\bm w_h - \widetilde{I}_k^{\partial K}\bm w_h\|_{0,\partial K} \|\div\bm w_h\|_{0,\partial K} 
		\nonumber \\
		&\lesssim h_K|\bm w_h|_{1,\partial K} \|\div\bm w_h\|_{0,\partial K} 
		\nonumber \\
		&\lesssim |\IkK\bm w_h|_{1,K} \|\div\bm w_h\|_{0,K},
	\end{align*}
	which, together with \eqref{Proof=CVE3D=DivNorm=Main}, yields \eqref{Property=CVE3D=Div}.
\end{proof}

\begin{lemma}\label{Lemma=NormEquivalenceCVE3D}
	For any $\bm{w}_h \in \bm W_k^{\mathrm{c}}(K)$, it holds the norm equivalence
	\begin{equation*}
		|\bm w_h|_{m,K} \eqsim |\IkK \bm w_h|_{m,K} ,
		\quad	m = 0,1.
	\end{equation*}
\end{lemma}
\begin{proof}
		Following the arguments in \cite{2026ZhaoJikun-SFVEMPoisson}, for any $\bm w_h \in \bm W_k^{\mathrm{c}}(K)$, we readily obtain the upper bound
		\begin{equation*}
			|\IkK \bm w_h|_{m,K} \lesssim |\bm w_h|_{m,K},
			\quad m = 0,1.
		\end{equation*}
		To complete the norm equivalence, it therefore suffices to establish the corresponding lower bound
		\begin{equation}\label{Property=CVE3D=IkKLowerBound}
			|\bm w_h|_{m,K} \lesssim |\IkK \bm w_h|_{m,K},
			\quad m = 0,1.
		\end{equation}
		Let $\bm\sigma = \nabla\bm w_h + s \mathbb I$. Recalling the decomposition from Lemma \ref{Lemma=Norm=CVEqkPlusS}, we have
		\begin{equation*}
			-\Delta\bm w_h = \bm q_k^{\perp} + \nabla s, \quad
			\bm q_k^{\perp} \in \bm G_k^{\perp}(K),\quad
			s\in L_0^2(K),
		\end{equation*}
		which immediately yields $\div \bm \sigma = -\bm q_k^{\perp}$. Consequently, applying integration by parts \cite{2023MengJian-StokesLikeVEProperty} leads to 
		\begin{equation}\label{Proof=Norm=CVE3DMain}
			|\bm w_h-P_0^K\bm w_h|_{1,K}^2
			=\langle\bm w_h-P_0^K\bm w_h,\bm\sigma\bm n_K\rangle_{\partial K}
			+(\bm w_h-P_0^K\bm w_h,\bm q_k^\perp)_K
			-(\div\bm w_h,s)_K.
		\end{equation}
		Here, $\langle\cdot,\cdot\rangle_{\partial K}$ denotes the duality pairing between $H^{1/2}(\partial K;\mathbb R^3)$ and $H^{-1/2}(\partial K;\mathbb R^3)$.
		For the first term in \eqref{Proof=Norm=CVE3DMain}, applying the trace inequality together with \eqref{Property=CVE3D=Boundary} and \eqref{Property=CVE3D=BoundaryToPoly} yields
		\begin{align*}
			\|\bm w_h-P_0^K\bm w_h\|_{\frac{1}2,\partial K}
			&\lesssim h_K^{-\frac{1}2} \|\bm w_h - P_0^K\bm w_h\|_{0,\partial K} 
			+ h_K^{\frac{1}2}|\bm w_h|_{1,\partial K}
			\nonumber\\
			&\lesssim h_K^{-\frac{1}2}\|\IkK\bm w_h - P_0^K\IkK\bm w_h\|_{0,\partial K} + |\IkK\bm w_h|_{1,K}
			\nonumber \\
			&\lesssim |\IkK\bm w_h|_{1,K}.
		\end{align*}
	    Moreover, using the trace inequality on $\bm H(\mathrm{div};K)$ and Lemma \ref{Lemma=Norm=CVEqkPlusS}, we obtain
	    $$\Big\|\bm \sigma \bm n_K \Big\|_{-\frac{1}2,\partial K}
	    \lesssim \|\bm\sigma\|_{0,K} + h_K\|-\bm q_k^\perp\|_{0,K}
	    \lesssim |\bm w_h|_{1,K}.$$
	    Combining the above two estimates gives
	    \begin{equation}\label{Proof=Norm=CVE3DPart1}
	    	\left|\langle\bm w_h-P_0^K\bm w_h,\bm\sigma\bm n_K\rangle_{\partial K}\right|
	    	\leq \|\bm w_h-P_0^K\bm w_h\|_{\frac{1}2,\partial K}
	    	\|\bm\sigma\bm n_K\|_{-\frac{1}2,\partial K}
	    	\lesssim |\IkK\bm w_h|_{1,K} |\bm w_h|_{1,K}.
	    \end{equation}
		For the second term in \eqref{Proof=Norm=CVE3DMain}, there exists a unique decomposition
		\begin{equation*}
			\bm q_k^{\perp} = \bm q_{k-2}^{\perp} + \widetilde{\bm q},
			\quad
			\bm q_{k-2}^{\perp} \in \bm G_{k-2}^{\perp}(K),\quad
			\widetilde{\bm q} \in \Gkk(K),
		\end{equation*}
		satisfying $\|\bm q_{k-2}^{\perp}\|_{0,K} + \|\widetilde{\bm q}\|_{0,K}\lesssim\|\bm q_k^{\perp}\|_{0,K}$. 
		Observing that $P_0^K\bm w_h = P_0^K\IkK\bm w_h$, we deduce from \eqref{Property=CVE3D=PikK} and Lemma \ref{Lemma=Norm=CVEqkPlusS} that
		\begin{align}
			(\bm w_h - P_0^K\bm w_h,\bm q_k^{\perp})_K
			&= (\IkK\bm w_h-P_0^K\IkK\bm w_h,\bm q_{k-2}^{\perp})_K
			+ (\Pi_k^K(\bm w_h-P_0^K\bm w_h),\widetilde{\bm q})_K
			\nonumber \\
			&\lesssim \|\IkK\bm w_h-P_0^K\IkK\bm w_h\|_{0,K}
			\|\bm q_{k-2}^{\perp}\|_{0,K}
			+ \|\IkK(\bm w_h - P_0^K\bm w_h)\|_{0,K}\|\widetilde{\bm q}\|_{0,K}
			\nonumber \\
			&\lesssim |\IkK\bm w_h|_{1,K}|\bm w_h|_{1,K}.
			\label{Proof=norm=CVE3DPart2}
		\end{align}
		For the last term in \eqref{Proof=Norm=CVE3DMain},
		it follows from \eqref{Property=CVE3D=Div} and Lemma \ref{Lemma=Norm=CVEqkPlusS} that
		\begin{equation}\label{Proof=Norm=CVE3DPart3}
			(\div\bm w_h, s)_K 
			\lesssim \|\div\bm w_h\|_{0,K} \|s\|_{0,K}
			\lesssim |\IkK\bm w_h|_{1,K}|\bm w_h|_{1,K}.
		\end{equation}
		Substituting \eqref{Proof=Norm=CVE3DPart1}--\eqref{Proof=Norm=CVE3DPart3} into \eqref{Proof=Norm=CVE3DMain} completes the proof of the lower bound \eqref{Property=CVE3D=IkKLowerBound} for $m=1$. For the case $m=0$, we readily obtain
		\begin{equation*}
			\norm{\bm{w}_h}_{0,K} 
			\lesssim \norm{\bm{w}_h - P_0^K\bm{w}_h}_{0,K} + \norm{P_0^K(\IkK\bm{w}_h)}_{0,K}
			\lesssim h_K\abs{\IkK\bm{w}_h}_{1,K} + \norm{\IkK\bm{w}_h}_{0,K}
			\lesssim \norm{\IkK\bm{w}_h}_{0,K}.
		\end{equation*}
\end{proof}

\subsection{The SFVEM formulation and error estimates}
We define the global conforming VE space by
\begin{equation*}
	\bm W_h = \left\{ \bm w_h \in H_0^1(\Omega;\mathbb R^d):\;
	\bm w_h|_K \in \bm W_k^{\mathrm{c}}(K),\ K \in \mathcal{T}_h \right\}.
\end{equation*}
Equipped with this space, we proceed to analyze the error estimates for the conforming SFVEM \eqref{StokesProblem=Discrete}. Unlike standard VEMs and other SFVEM formulations where the right-hand side is given by $\langle \bm f_h, \bm w_h \rangle = (\bm f, Q_k^h \bm w_h)$, the interpolation-based SFVEM allows us to define this functional instead by
\begin{equation*}
	\langle \bm f_h, \bm w_h \rangle := (\bm f, \Ikh \bm w_h), \quad \bm w_h \in \bm W_h,
\end{equation*}
although the standard definition can also be employed if desired, where $\Ikh$ denotes the global counterpart of the local operator $\IkK$. As detailed in Subsections \ref{Subsection=C0SFVEM2D}--\ref{Subsection=C0SFVEM3D}, the interpolation operator $\IkK$ constructed in both two and three dimensions satisfies the assumptions \eqref{Assume=IkK=kPolynomial}--\eqref{Assume=IkK=Norm} in the unified framework. Consequently, we can establish the following error estimates.
\begin{theorem}
	Let $(\bm u,p)\in
	\left( H_0^1(\Omega;\mathbb R^d)\cap H^{k+1}(\Omega;\mathbb R^d) \right)
	\times  \left( L_0^2(\Omega)\cap H^{k}(\Omega) \right)$ be the solution to \eqref{StokesProblem=continuous}, and let $(\bm u_h,p_h) \in \bm{W}_h \times Q_h$ be the solution to \eqref{StokesProblem=Discrete}, where the right-hand side is defined by
	$\langle \bm f_h, \bm w_h \rangle = (\bm f, \Ikh \bm w_h)$.
	Then it holds that
	\begin{align*}
		|\bm u - \bm u_h|_{1} + \|p - p_h\|_{0}
		\lesssim h^k \left( |\bm u|_{k+1} + |p|_{k} \right).
	\end{align*}
\end{theorem}
\begin{proof}
	The result follows from Theorem~\ref{Theorem=abstractVEM} once suitable bounds for the consistency error terms $N_h^1$ and $N_h^2$ are established. For any $\bm w_h \in \bm W_h$, applying integration by parts yields
	\begin{align}
		(\nabla_h \bm u,\nabla_h \Ikh\bm w_h)
		+ b_h(\bm w_h,p) - \langle\bm f_h,\bm w_h\rangle
		&= 
		(\nabla_h \bm u,\nabla_h\Ikh\bm w_h)
		- (Q_{k-1}^h\div_h\bm w_h,p) + (\Delta\bm u - \nabla p,\Ikh\bm w_h)
		\nonumber\\
		&= - (\div_h\bm w_h,p) + (\nabla p, -\Ikh\bm w_h)
		\nonumber\\
		&= (\nabla p - Q_{k-2}^h \nabla p,\bm w_h - \Ikh\bm w_h)
		\nonumber\\
		&\lesssim h^k|p|_{k}|\bm w_h|_{1}.
	\end{align}
	Taking the supremum over all $\bm w_h \in \bm W_h$ gives
	$$ N_h^1 \le N_h^2 \lesssim h^k |p|_k. $$
	Substituting these bounds into \eqref{Error=Velocity}--\eqref{Error=Pressure} then completes the proof.
\end{proof}

\section{The nonconforming SFVEM}\label{Section=5}
This section extends the construction to the nonconforming setting. 
\subsection{Virtual elements}
To define the nonconforming Stokes VE space uniformly for $d \in \{2,3\}$, we first specify the local facet space $\mathbb D_k(F)$ on a generic facet $F \in \mathcal F^1(K)$. In the two-dimensional case, we set 
\begin{equation*}
	\mathbb D_k(F) = \mathbb P_{k+1}(F),
\end{equation*}
whereas in the three-dimensional case, $\mathbb D_k(F)$ is defined as the Poisson-type VE space \cite{2020L.Veiga-3DStokesVEAndComplex}
\begin{equation*}
	\mathbb D_k(F) = \Big\{ w\in H^1(F):\ 
	\Delta_F w \in \mathbb P_{k+1}(F),\ 
	w|_e \in \mathbb P_{k}(e),\ e \in \mathcal F^1(F),\ 
	(w-\Pi_k^F w,q)_F = 0,\ 
	q\in\overline{\mathbb P}_{k+1}(F)\oplus\overline{\mathbb P}_{k}(F)
	\Big\}.
\end{equation*}
Building upon these facet spaces, the unified nonconforming Stokes VE space is defined on the polytope $K$ for $d \in \{2,3\}$ as
\begin{align}\label{Define=NCVE}
	\bm W_k^{\mathrm{nc}}(K) & = \Big\{ \bm w\in H^1(K;\mathbb R^d):\ 
	\bm w|_{F}\in \mathbb D_k(F;\mathbb R^d),\  F\in\mathcal F^1(K),\
	-\Delta\bm w-\nabla s\in \bm G_k^{\perp}(K),\ 
	s\in L_0^2(K), \nonumber\\
	& \div\bm w\in \mathbb P_{k-1}(K),\ 
	(\bm w - \Pi_k^K \bm w)|_e = \bm 0,\ e \in \mathcal F^2(K),\
	(\bm w - \Pi_k^K \bm w, \bm g)_K = 0,\ 
	\bm g\in\Gkk(K)\Big\}.
\end{align}
The associated DoFs for this unified space are given by
\begin{align*}
	& (\bm w,\bm q)_F, \quad \bm q \in \mathbb P_{k-1}(F;\mathbb R^d), \quad F \in \mathcal F^1(K), \\
	& (\bm w,\bm q)_K, \quad \bm q \in \mathbb P_{k-2}(K;\mathbb R^d).
\end{align*}
For any $\bm w_h \in \bm W_k^{\mathrm{nc}}(K)$, the projections $\Pi_k^K \bm w_h$, $Q_{k-1}^K \div \bm w_h$, and $Q_k^K \bm w_h$ remain explicitly computable. Since the construction of $\bm W_k^{\mathrm{nc}}(K)$ follows the same logic as the conforming case, the following lemma holds for both $d=2$ and $d=3$, using arguments similar to those in \cite{2023MengJian-StokesLikeVEProperty}.
\begin{lemma}\label{Lemma=Norm=NCVEqkPlusS}
	For any $\bm w_h \in \bm W_k^{\mathrm{nc}}(K)$, there exist unique $\bm q_k^{\perp} \in \bm G_k^{\perp}(K)$ and $s \in L_0^2(K)$ such that
	\begin{equation*}
		-\Delta\bm w_h = \bm q_k^{\perp} + \nabla s,
	\end{equation*} 
	and
	\begin{equation*}
		h_K \|\bm q_k^{\perp}\|_{0,K} + \|s\|_{0,K} \lesssim |\bm w_h|_{1,K}.
	\end{equation*}
\end{lemma}

\subsection{Interpolation in the two-dimensional case}\label{Subsection=NCSFVEM2D}
On the subdivision $\mathcal T_K$, we consider the macro Lagrange FE space $\mathbb P_k^{\Lambda}(\mathcal T_K;\mathbb R^2)$ with $\Lambda=(1,1)$.  
For any $\bm w_h \in \bm W_k^{\mathrm{nc}}(K)$, we define the interpolation operator $\JkK: \bm W_k^{\mathrm{nc}}(K) \to \mathbb P_k^{\Lambda}(\mathcal T_K;\mathbb R^2)$ as the unique function satisfying
\begin{align}
	&(\JkK \bm w_h - \Pi_k^K \bm w_h)(\delta) = 0,\quad 
	\delta\in\mathcal F^d(\mathcal T_K), 
	\label{DoF=NCFE2DInt=Vert}\\
	& (\JkK \bm w_h - \bm w_h, \bm q)_e = 0, \quad 
	\bm q \in\mathbb P_{k-1}(e;\mathbb R^2),\ e\in\mathcal F^{1,\partial}(\mathcal T_K), 
	\label{DoF=NCFE2DInt=EdgePar}\\
	& (\JkK \bm w_h - \Pi_k^K \bm w_h,\bm q)_e = 0, \quad 
	\bm q \in \mathbb P_{k-1}(e;\mathbb R^2),\ e\in\mathcal F^{1,I}(\mathcal T_K), 
	\label{DoF=NCFE2DInt=EdgeInt}\\
	&(\JkK\bm w_h - Q_k^K\bm w_h, \bm q)_T = 0,\quad 
	\bm q\in\mathbb P_{k-2}(T;\mathbb R^2),\ T\in\mathcal T_K.
	\label{DoF=NCFE2DInt=Face}
\end{align}

One can observe that the operator $\JkK$ is computable and satisfies both the $k$-degree polynomial preservation \eqref{Assume=IkK=kPolynomial} and the polynomial $\bm L^2$-orthogonality \eqref{Assume=IkK=L2orthogonality}.
For any $\bm w_h \in \bm W_k^{\mathrm{nc}}(K)$, the interpolation $\JkK$ exactly preserves the boundary values, that is,
\begin{equation}\label{Property=NCVE2D=Boundary}
	\JkK\bm w_h|_{\partial K} = \bm w_h|_{\partial K}.
\end{equation}
Moreover, the divergence satisfies
\begin{equation}\label{Property=NCVE2D=Div}
	(\div\bm w_h - \div\JkK\bm w_h, q)_K = 0,\quad q\in\mathbb P_{k-1}(K),
\end{equation}
which follows from
\begin{align*}
	(\div\bm w_h, q)_K
	&= (\bm w_h \cdot \bm n_K, q)_{\partial K} - (\bm w_h, \nabla q)_K \\
	&= (\JkK\bm w_h \cdot \bm n_K,q)_{\partial K} - (\JkK\bm w_h, \nabla q)_K 
	= (\div\JkK\bm w_h, q)_K.
\end{align*}
It holds for all $\bm q \in\mathbb P_k(K;\mathbb R^2)$ that
\begin{align*}
	(\nabla\bm w_h, \nabla\bm q)_K 
	&= (\bm w_h,\tfrac{\partial\bm q}{\partial\bm n_K})_{\partial K}
	- (\bm w_h,\Delta\bm q)_K
	\\
	&= (\JkK\bm w_h, \tfrac{\partial\bm q}{\partial\bm n_K})_{\partial K}
	- (\JkK\bm w_h,\Delta\bm q)_K
	= (\nabla \JkK\bm w_h, \nabla\bm q)_K,
\end{align*}
which, together with the definition of $\Pi_{k}^{K}$, implies
\begin{equation}\label{Property=NCVE2D=PikK}
	\Pi_k^K \bm w_h = \Pi_k^K \JkK\bm w_h.
\end{equation}

\begin{lemma}\label{Lemma=NormEquivalenceNCVE2D}
	For any given $\bm w_h \in \bm W_k^{\mathrm{nc}}(K)$, it holds the norm equivalence
	\begin{equation*}
		|\bm w_h|_{m,K} \eqsim |\JkK\bm w_h|_{m,K} ,
		\quad m = 0,1.
	\end{equation*}
	\begin{proof}
		The interpolation operator $\JkK$ designed for the nonconforming element satisfies properties \eqref{Property=NCVE2D=Boundary}--\eqref{Property=NCVE2D=PikK}, which are analogous to the corresponding properties \eqref{Property=CVE2D=Boundary}--\eqref{Property=CVE2D=PikK} of the conforming element. 
		Hence, the norm equivalence follows directly from Lemma~\ref{Lemma=NormEquivalenceCVE2D}.
	\end{proof}
\end{lemma}

\subsection{Interpolation in the three-dimensional case}\label{Subsection=NCSFVEM3D}
Let $K \in \mathcal T_h$ be a polyhedron and $F \in \mathcal F^1(K)$ one of its faces. We define the interpolation operator $\widetilde J_k^{\partial K}|_F := \JkF$ from $\mathbb D_k(F;\mathbb R^3)$ to $\mathbb P_k^{\Lambda}(\mathcal T_F;\mathbb R^3)$ with $\Lambda=(0,2)$ by
\begin{align}
	&(\JkF\bm w_h)|_e = \bm w_h|_e,\quad
	e\in\mathcal F^{1,\partial}(\mathcal T_F), 
	\label{DoF=NCFE3DIntFace=Boundary} \\
	&\JkF \bm w_h(\delta)=\Pi_k^F\bm w_h(\delta),\quad
	\delta\in\mathcal F^{2,I}(\mathcal T_F),
	\label{DoF=NCFE3DIntFace=VertIntFace}\\
	& (\JkF \bm w_h - \Pi_{k}^{F}\bm w_h, \bm q)_e=0,\quad \bm q\in\mathbb P_{k-2}(e;\mathbb R^3),\  e\in\mathcal F^{1,I}(\mathcal T_F),
	\label{DoF=NCFE3DIntFace=EdgeIntFace}\\
	&(\JkF\bm w_h-Q_k^F\bm w_h,\bm q)_\tau=0,\quad \bm q\in\mathbb P_{k-1}(\tau;\mathbb R^3),\ \tau\in\mathcal T_F.
	\label{DoF=NCFE3DIntFace=FacePar}
\end{align}
It is straightforward to verify that
\begin{equation}\label{DoF=NCFE3DInt=FacePar}
	(\bm w_h - \JkF \bm w_h , \bm q)_{F}=0,
	\quad \bm q\in\mathbb P_{k-1}(F;\mathbb R^3), \ F\in\mathcal F^1(K),
\end{equation}
so that the interpolation $\JkF$ preserves the $\bm L^2$-orthogonality on each face.
Next, for any $\bm q \in \mathbb P_k(F;\mathbb R^3)$, integration by parts yields
\begin{align*}
	(\nabla\bm w_h, \nabla\bm q)_F 
	&= (\bm w_h,\tfrac{\partial\bm q}{\partial\bm n_F})_{\partial F}
	- (\bm w_h,\Delta\bm q)_F
	\\
	&= (\JkF\bm w_h, \tfrac{\partial\bm q}{\partial\bm n_F})_{\partial F}
	- (\JkF\bm w_h,\Delta\bm q)_F = (\nabla \JkF\bm w_h, \nabla\bm q)_F,
\end{align*}
which, in view of the definition of $\Pi_k^F$, immediately implies
\begin{equation}
	\Pi_k^F \bm w_h = \Pi_k^F \JkF\bm w_h.
\end{equation}
Consequently, following the argument in \cite{2026ZhaoJikun-SFVEMPoisson}, we obtain the equivalence of norms
\begin{equation}\label{Property=NCVE3D=Boundary}
	|\bm w_h|_{m,F} 
	\eqsim |\widetilde J_k^F \bm w_h|_{m,F},
	\quad	m = 0,1,
\end{equation}

Then, we define a macro Lagrange FE space $\mathbb P_k^{\Lambda}(\mathcal T_K;\mathbb R^3)$ with $\Lambda=(0,2,2)$. Given $\bm w_h \in \bm W_k^{\mathrm{nc}}(K)$, we construct the interpolation operator 
$\JkK: \bm W_k^{\mathrm{nc}}(K) \to \mathbb P_k^{\Lambda}(\mathcal T_K;\mathbb R^3)$ by imposing
\begin{align}
	&(\JkK\bm w_h) |_{F} = \JkF(\bm w_h|_F),\quad F\in \mathcal F^{1}(K),
	\label{DoF=NCFE3DInt=Boundary}\\
	&\JkK \bm w_h(\delta)=\Pi_k^K \bm w_h(\delta),\quad\delta\in\mathcal F^{d,I} (\mathcal T_K),
	\label{DoF=NCFE3DInt=VertIntCell}\\
	& (\JkK \bm w_h - \Pi_k^K \bm w_h, \bm q)_{F} = 0,\quad \bm q\in\mathbb P_{k-r}(F;\mathbb R^3),\  F\in\mathcal F^{r,I}( \mathcal T_K),\ r=1,2,
	\label{DoF=NCFE3DInt=FaceIntCell}\\
	& (\JkK \bm w_h - Q_k^K \bm w_h, \bm q)_T=0,\quad \bm q\in\mathbb P_{k-2}(T;\mathbb R^3),\ T\in\mathcal T_K.
	\label{DoF=NCFE3DInt=Cell}
\end{align}
The operator $\JkK$ is computable and satisfies both the $k$-degree polynomial preservation \eqref{Assume=IkK=kPolynomial} and the polynomial $\bm L^2$-orthogonality \eqref{Assume=IkK=L2orthogonality}.
By applying integration by parts together with \eqref{DoF=NCFE3DInt=FacePar} and \eqref{Assume=IkK=L2orthogonality}, the construction of $\JkK$ enables the derivation of estimates for both the projection $\Pi_k^K \bm w_h$ and the divergence $\div \bm w_h$.
\begin{lemma}
	For any $\bm w_h \in \bm W_k^{\mathrm{nc}}(K)$, it holds that
	\begin{align*}
		& \Pi_k^K \bm w_h = \Pi_k^K \JkK\bm w_h, 
		\\ 
		& (\div\bm w_h - \div\JkK\bm w_h, q)_K = 0, \quad q\in\mathbb P_{k-1}(K). 
	\end{align*}
\end{lemma}

Using definition \eqref{DoF=NCFE3DInt=Boundary} together with the trace and inverse inequalities, we obtain
\begin{equation*}
	|\bm w_h|_{1,\partial K} 
	\lesssim |\widetilde J_k^{\partial K} \bm w_h|_{1,\partial K}
	\lesssim h_K^{-\frac{1}2}|\widetilde J_k^K \bm w_h|_{1,K}.
\end{equation*}
By an argument similar to that used in Lemma \ref{Lemma=NormEquivalenceCVE3D} we obtain the following result.
\begin{lemma}\label{Lemma=NormEquivalenceNCVE3D}
	For any given $\bm w_h \in \bm W_k^{\mathrm{nc}}(K)$, it holds the norm equivalence
	\begin{equation*}
		|\bm w_h|_{m,K} \eqsim |\JkK \bm w_h|_{m,K} ,
		\quad	m = 0,1.
	\end{equation*}
\end{lemma}

\subsection{The SFVEM formulation and error estimates}
We define the global nonconforming VE space by
\begin{equation*}
	\bm W_h = \left\{ \bm w_h \in L^2(\Omega;\mathbb R^d):\;
	\bm w_h|_K \in \bm W_k^{\mathrm{nc}}(K),\ K \in \mathcal{T}_h,\ 
	([\bm w_h]_F, \bm q)_F = 0,\ \bm q \in \mathbb P_{k-1}(F;\mathbb R^d),\ F\in \mathcal F^1(\mathcal T_h) \right\}.
\end{equation*}
Based on this global space, we now proceed to the error analysis for the nonconforming SFVEM \eqref{StokesProblem=Discrete}. Similar to the conforming case, the right-hand side is defined by
\begin{equation*}
	\langle \bm f_h, \bm w_h \rangle = (\bm f, \Jkh \bm w_h), \quad \bm w_h \in \bm W_h,
\end{equation*}
where $\Jkh$ denotes the global counterpart of the local operator $\JkK$.
Since the nonconforming interpolation operator satisfies the required assumptions \eqref{Assume=IkK=kPolynomial}--\eqref{Assume=IkK=Norm}, we obtain the following error estimates.
\begin{theorem}
	Let $(\bm u,p)\in
	\left( H_0^1(\Omega;\mathbb R^d)\cap H^{k+1}(\Omega;\mathbb R^d) \right)
	\times  \left( L_0^2(\Omega)\cap H^{k}(\Omega) \right)$ be the solution to \eqref{StokesProblem=continuous}, and let $(\bm u_h,p_h) \in \bm{W}_h \times Q_h$ be the solution to \eqref{StokesProblem=Discrete}, where the right-hand side is defined by
	$\langle \bm f_h, \bm w_h \rangle = (\bm f, \Jkh \bm w_h)$.
	Then it holds that
	\begin{align*}
		|\bm u - \bm u_h|_{1,h} + \|p - p_h\|_{0}
		\lesssim h^k \left( |\bm u|_{k+1} + |p|_{k} \right).
	\end{align*}
\end{theorem}
\begin{proof}
	Since Theorem~\ref{Theorem=abstractVEM} provides a general error framework, it suffices to estimate the nonconforming consistency terms $N_h^1$ and $N_h^2$. 
	In the nonconforming setting, special attention must be paid to the consistency errors arising from the lack of full continuity across element interfaces. 
	For any $\bm w_h \in \bm W_h$, applying integration by parts and \eqref{Assume=IkK=L2orthogonality} yields
	\begin{align*}
		&(\nabla_h \bm u,\nabla_h \Jkh\bm w_h)
		+ b_h(\bm w_h,p) - \langle\bm f_h,\bm w_h\rangle
		\\
		&= 
		(\nabla_h \bm u,\nabla_h\Jkh\bm w_h)
		- (\div_h\bm w_h,p) + (\Delta\bm u - \nabla p,\Jkh\bm w_h)
		\\
		&= \sum_{F\in \mathcal F^1(\mathcal T_h)}
		\Big((\nabla\bm u-p\mathbb I)\bm n_F,[\Jkh\bm w_h]\Big)_F
		+ (p-Q_{k-1}^h p,\div_h(\Jkh\bm w_h-\bm w_h)).
	\end{align*}
	Applying the weak continuity of the global space, standard approximation properties, and the norm equivalence \eqref{Assume=IkK=Norm}, we obtain the bound
	\begin{equation*}
		(\nabla_h \bm u,\nabla_h \Jkh\bm w_h) + b_h(\bm w_h,p) - \langle\bm f_h,\bm w_h\rangle 
		\lesssim h^k \big( |\bm u|_{k+1} + |p|_k \big) |\bm w_h|_{1,h}.
	\end{equation*}
	Taking the supremum over all $\bm w_h \in \bm W_h$ yields
	$$ N_h^1 \le N_h^2 \lesssim h^k \big( |\bm u|_{k+1} + |p|_k \big). $$
	Substituting these bounds into \eqref{Error=Velocity}--\eqref{Error=Pressure} completes the proof.
\end{proof}

\begin{remark}
	The nonconforming VE space considered in this section satisfies $\div_h\bm W_h\subset Q_h$, so the discrete velocity is exactly divergence-free on each element, $\div_h\bm u_h=0$. For the nonconforming elements introduced in \cite{2016A.Cangiani-NCVEMStokes}, the discrete incompressibility condition only guarantees $Q_{k-1}^h\div_h\bm u_h=0$. The abstract framework in Section~\ref{Section=3} also accommodates such spaces, provided that the interpolation assumptions \eqref{Assume=IkK=kPolynomial}--\eqref{Assume=IkK=Norm} and the discrete inf-sup condition \eqref{Discrete=infsup} are satisfied.
\end{remark} 

\section{Numerical results}\label{Section=6}
In this section, we examine the numerical performance of the proposed conforming and nonconforming SFVEMs. We first test the optimal convergence for manufactured solutions in two and three dimensions. We then solve the lid-driven cavity problem by using the conforming SFVEM. Besides, we also compare the conforming SFVEM with the standard conforming VEM by solving a Stokes problem with boundary layer.

\subsection{Convergence tests}\label{Subsection=Convergence}
We consider the Stokes problem \eqref{StokesProblem=continuous} on the unit square or cube $\Omega=(0,1)^d$, $d=2,3$, with homogeneous Dirichlet boundary conditions. The body force is prescribed as $\bm f=-\Delta\bm u+\nabla p$ using the following exact solutions:
\begin{equation*}
	\begin{aligned}
		d=2:\qquad & \bm{u}=\mathrm{curl}\psi=\Big(\frac{\partial\psi}{\partial {x_2}},-\frac{\partial\psi}{\partial {x_1}}\Big)^{\mathsf T},\quad \psi=\frac{(1-\cos(2\pi x_1))(1-\cos(2\pi x_2))}{2\pi},\quad p=x_1x_2^2-\frac{1}{6},\\
		d=3:\qquad & \bm{u}=\nabla\times\bigl((1,1,1)^{\mathsf T}\psi\bigr),\quad \psi=\prod_{j=1}^{3}\sin^2(\pi x_j),\quad p=x_1x_2^2x_3^3-\frac{1}{24}.
	\end{aligned}
\end{equation*}

\begin{figure}[H]
	\centering
	\begin{subfigure}[t]{0.49\textwidth}
		\centering
		\includegraphics[width=0.9\linewidth]{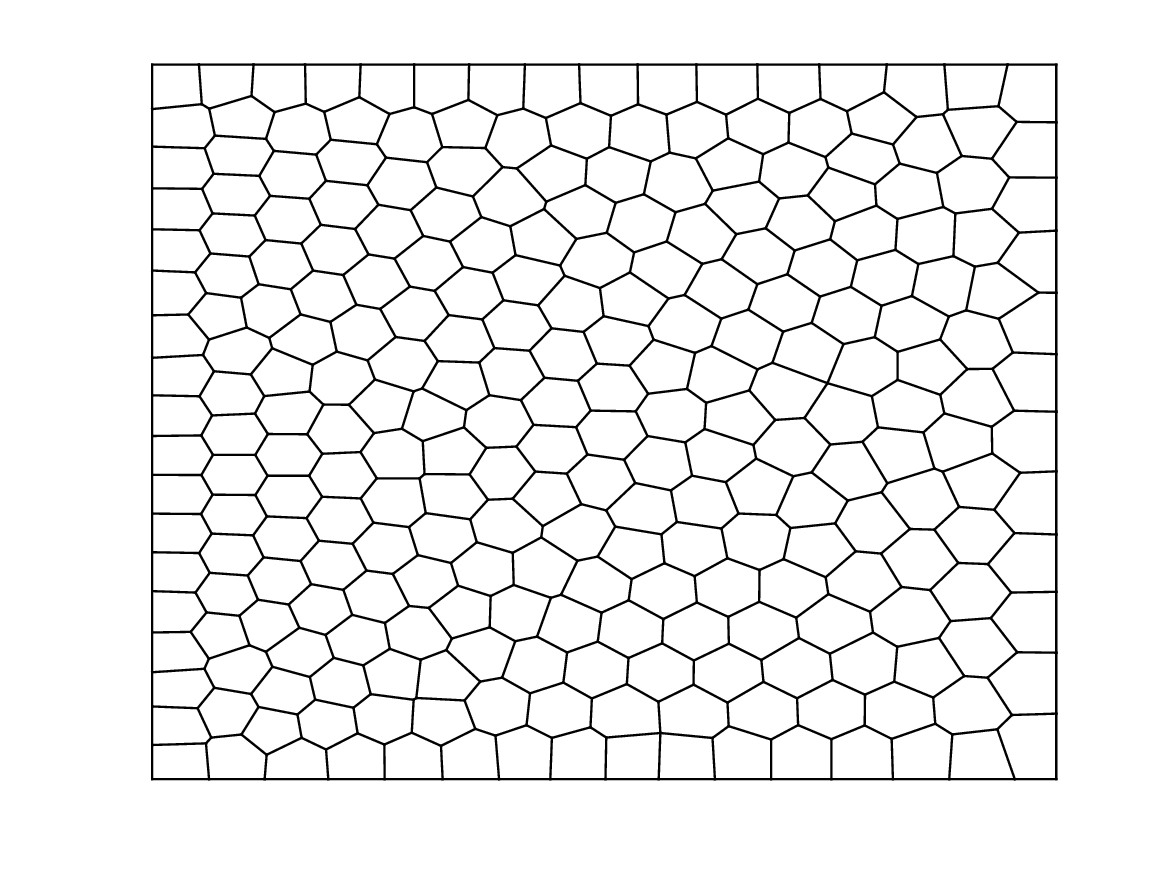}
		\caption{Voronoi mesh $\mathcal{T}_{h,\mathrm{2D}}^1$}
		\label{figure=Mesh=Voronoi2D}
	\end{subfigure}
	\hfill
	\begin{subfigure}[t]{0.49\textwidth}
		\centering
		\includegraphics[width=0.9\linewidth]{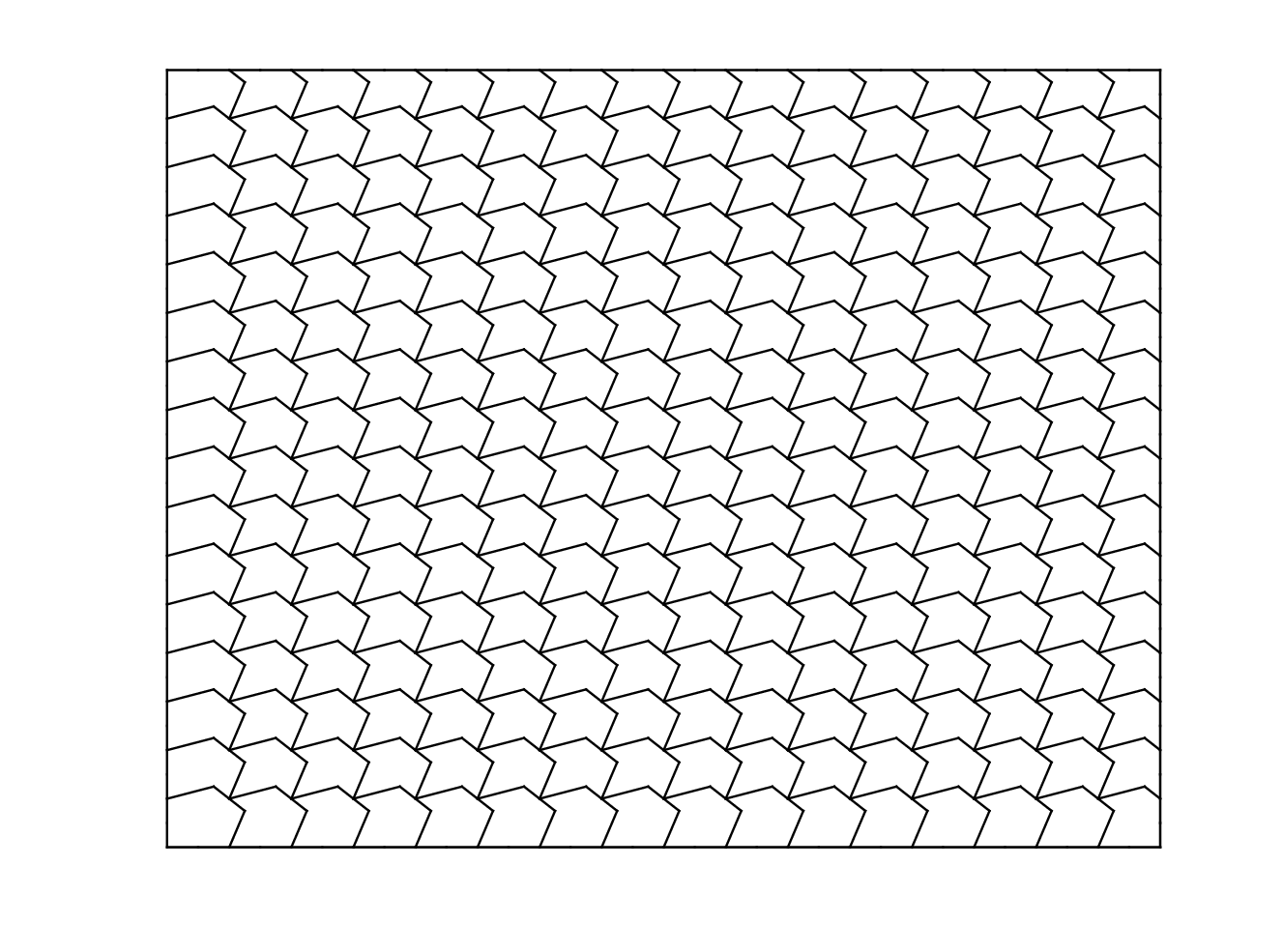}
		\caption{Nonconvex mesh $\mathcal{T}_{h,\mathrm{2D}}^2$}
		\label{figure=Mesh=Nonconvex2D}
	\end{subfigure}

	\begin{subfigure}[t]{0.49\textwidth}
		\centering
		\includegraphics[width=0.7\linewidth]{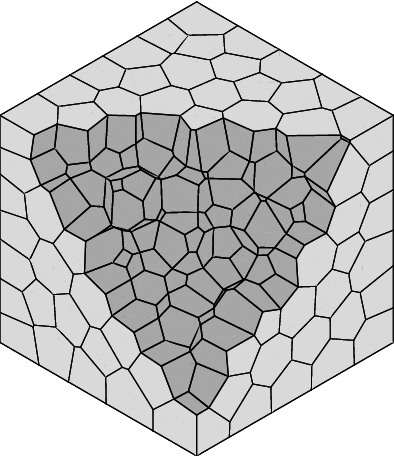}
		\caption{CVT mesh $\mathcal{T}_{h,\mathrm{3D}}^1$}
		\label{figure=Mesh=CVT3D}
	\end{subfigure}
	\hfill
	\begin{subfigure}[t]{0.49\textwidth}
		\centering
		\includegraphics[width=0.7\linewidth]{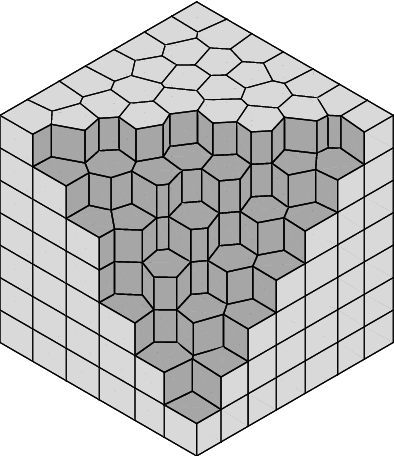}
		\caption{Prism mesh $\mathcal{T}_{h,\mathrm{3D}}^2$}
		\label{figure=Mesh=Prism3D}
	\end{subfigure}
	\caption{The two-dimensional and three-dimensional meshes used in the numerical experiments.}
	\label{figure=Meshes2D3D}
\end{figure}

For the two-dimensional case, the unit square $\Omega$ is partitioned into the Voronoi mesh $\mathcal{T}_{h,\mathrm{2D}}^1$ and the nonconvex polygonal mesh $\mathcal{T}_{h,\mathrm{2D}}^2$, as shown in Figures~\ref{figure=Mesh=Voronoi2D} and~\ref{figure=Mesh=Nonconvex2D}. The simplicial submesh of each polygon is constructed by connecting the barycenter of each polygon to its vertices.
For the three-dimensional case, the unit cube $\Omega$ is partitioned into the centroidal Voronoi tessellation (CVT) mesh $\mathcal{T}_{h,\mathrm{3D}}^1$ and the prism mesh $\mathcal{T}_{h,\mathrm{3D}}^2$, as shown in Figures~\ref{figure=Mesh=CVT3D} and~\ref{figure=Mesh=Prism3D}. For each polyhedron, the simplicial submesh is constructed by first connecting the barycenter of each polygonal face to its vertices, thereby subdividing the face into triangles, and then connecting the barycenter of the polyhedron to the vertices of each resulting triangle to form tetrahedra.

To quantify the observed convergence rates, we compute the experimental order of convergence (EOC) from the errors on the two finest mesh levels:
\[
\mathrm{EOC}
=
\frac{\log\bigl(E(h_{l-1})/E(h_l)\bigr)}
{\log\bigl(h_{l-1}/h_l\bigr)},
\qquad h_l<h_{l-1},
\]
where $E(h)$ denotes the corresponding velocity or pressure error, and $h_{l-1}$ and $h_l$ are the mesh sizes of the two finest levels.
The EOCs are reported in the legends. The numbers beside the triangles in the lower right corners indicate the reference convergence orders.

\begin{figure}[p]
	\centering
	\begin{subfigure}[t]{0.49\textwidth}
		\centering
		\includegraphics[width=0.7\linewidth]{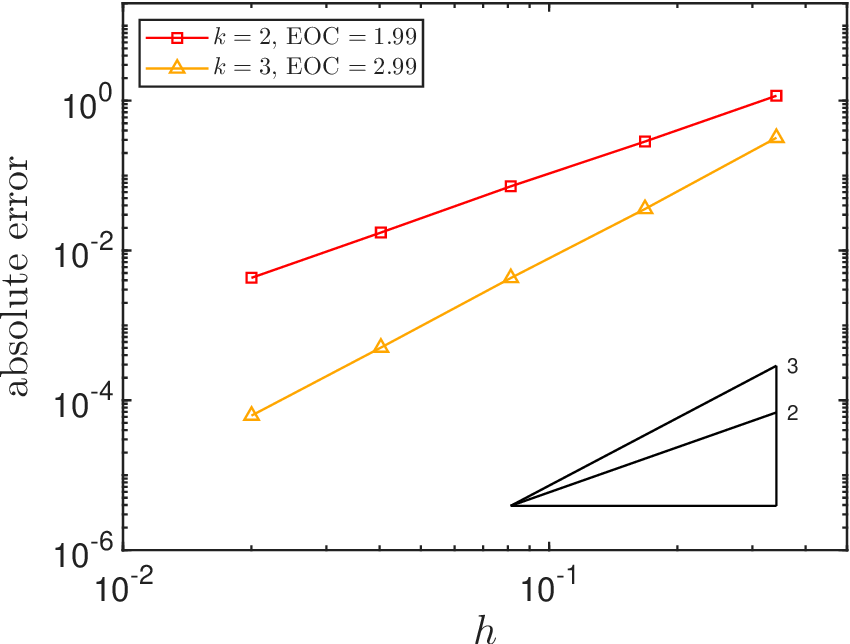}
		\caption{Voronoi mesh $\mathcal{T}_{h,\mathrm{2D}}^1$}
		\label{Figure=Velocity=H1Error=C0SFVEM=Voronoi}
	\end{subfigure}
	\hfill
	\begin{subfigure}[t]{0.49\textwidth}
		\centering
		\includegraphics[width=0.7\linewidth]{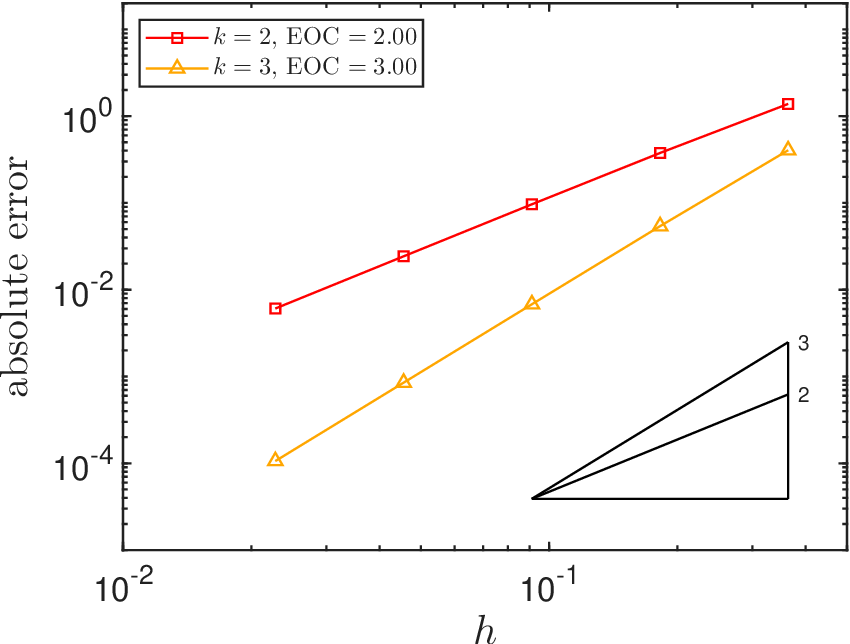}
		\caption{Nonconvex mesh $\mathcal{T}_{h,\mathrm{2D}}^2$}
		\label{Figure=Velocity=H1Error=C0SFVEM=Nonconvex}
	\end{subfigure}
	
	\begin{subfigure}[t]{0.49\textwidth}
		\centering
		\includegraphics[width=0.7\linewidth]{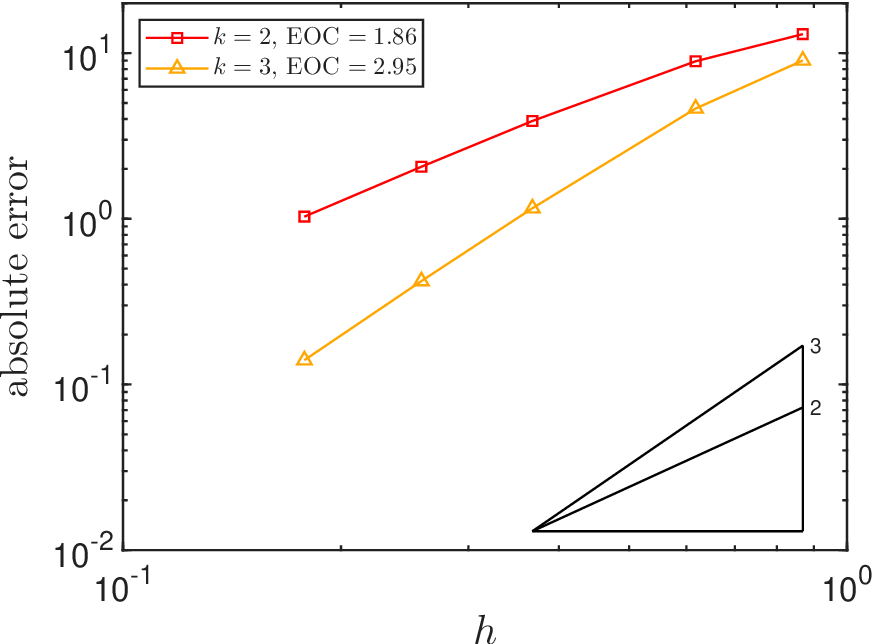}
		\caption{CVT mesh $\mathcal{T}_{h,\mathrm{3D}}^1$}
		\label{Figure=Velocity=H1Error=C0SFVEM=CVT}
	\end{subfigure}
	\hfill
	\begin{subfigure}[t]{0.49\textwidth}
		\centering
		\includegraphics[width=0.7\linewidth]{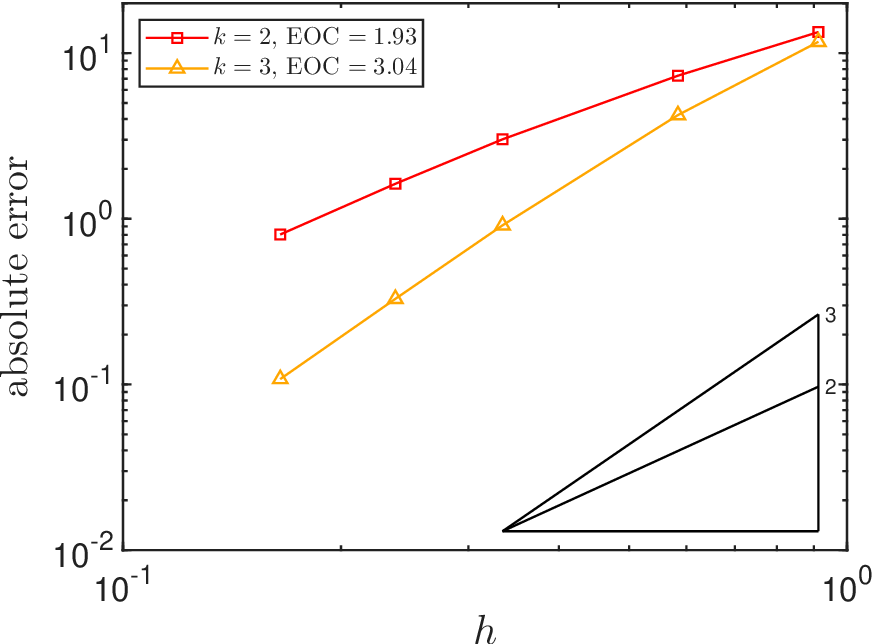}
		\caption{Prism mesh $\mathcal{T}_{h,\mathrm{3D}}^2$}
		\label{Figure=Velocity=H1Error=C0SFVEM=Prism}
	\end{subfigure}
	\caption{The velocity error $|\boldsymbol{u}-\widetilde I_k^h\boldsymbol{u}_h|_1$ of the conforming SFVEM with $k=2,3$.}
	\label{Figure=Velocity=H1Error=C0SFVEM}

	\par\medskip

	\begin{subfigure}[t]{0.49\textwidth}
		\centering
		\includegraphics[width=0.7\linewidth]{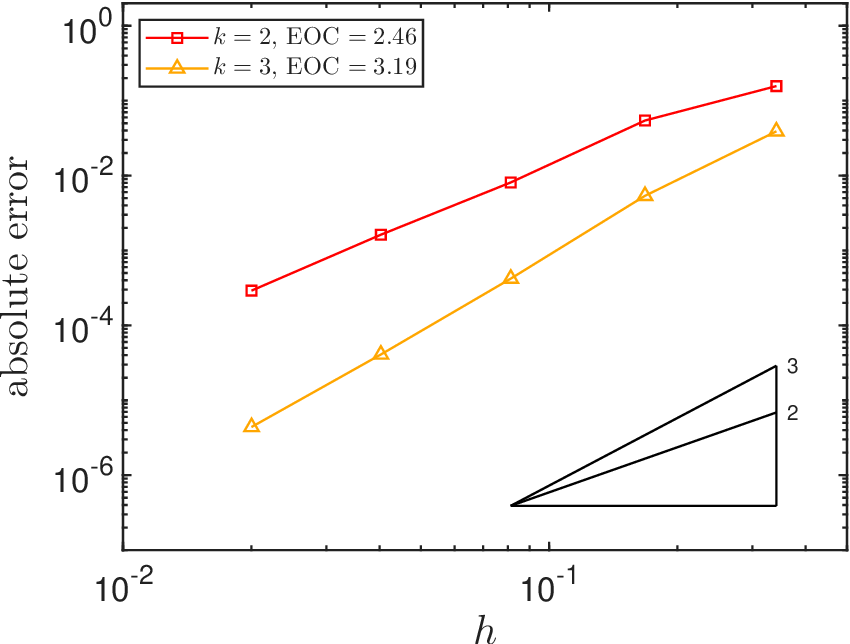}
		\caption{Voronoi mesh $\mathcal{T}_{h,\mathrm{2D}}^1$}
		\label{Figure=Pressure=L2Error=C0SFVEM=Voronoi}
	\end{subfigure}
	\hfill
	\begin{subfigure}[t]{0.49\textwidth}
		\centering
		\includegraphics[width=0.7\linewidth]{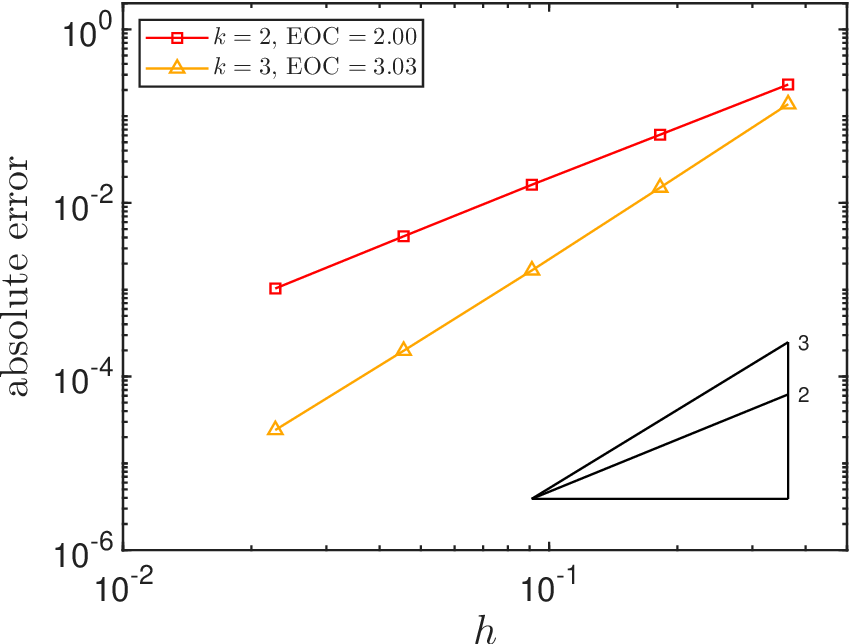}
		\caption{Nonconvex mesh $\mathcal{T}_{h,\mathrm{2D}}^2$}
		\label{Figure=Pressure=L2Error=C0SFVEM=Nonconvex}
	\end{subfigure}
	
	\begin{subfigure}[t]{0.49\textwidth}
		\centering
		\includegraphics[width=0.7\linewidth]{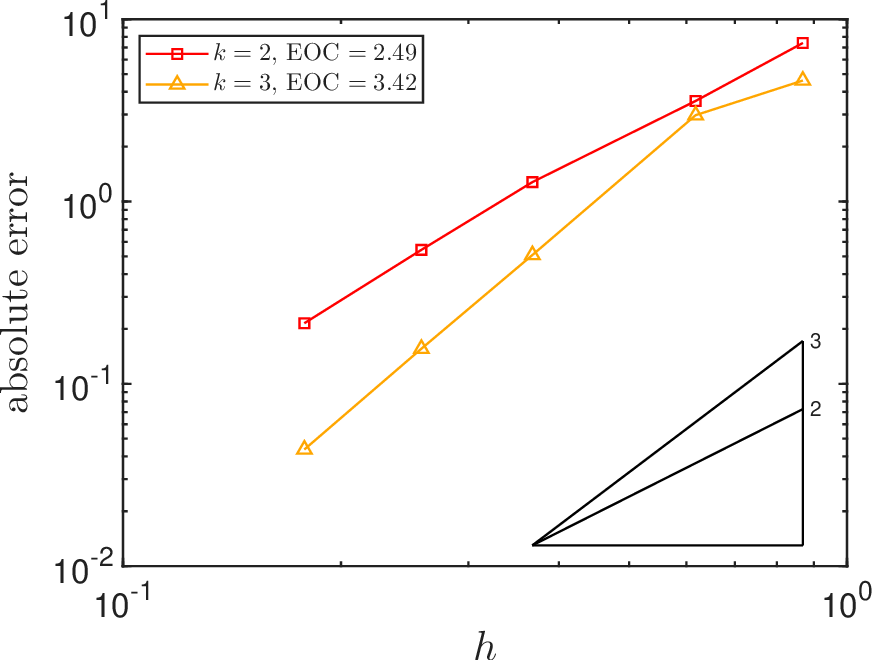}
		\caption{CVT mesh $\mathcal{T}_{h,\mathrm{3D}}^1$}
		\label{Figure=Pressure=L2Error=C0SFVEM=CVT}
	\end{subfigure}
	\hfill
	\begin{subfigure}[t]{0.49\textwidth}
		\centering
		\includegraphics[width=0.7\linewidth]{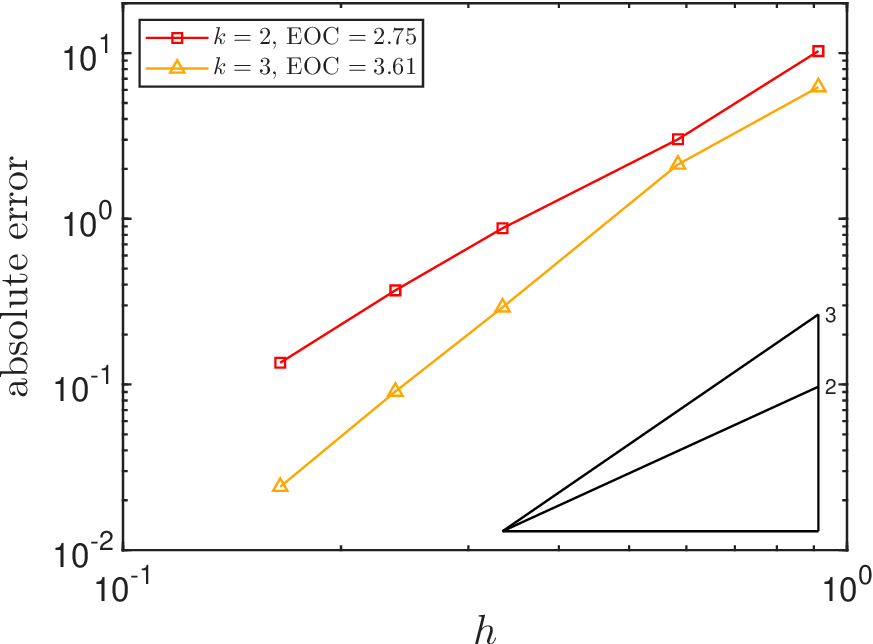}
		\caption{Prism mesh $\mathcal{T}_{h,\mathrm{3D}}^2$}
		\label{Figure=Pressure=L2Error=C0SFVEM=Prism}
	\end{subfigure}
	\caption{The pressure error $\|p-p_h\|_0$ of the conforming SFVEM with $k=2,3$.}
	\label{Figure=Pressure=L2Error=C0SFVEM}
\end{figure}

\begin{figure}[p]
	\centering
	\begin{subfigure}[t]{0.49\textwidth}
		\centering
		\includegraphics[width=0.7\linewidth]{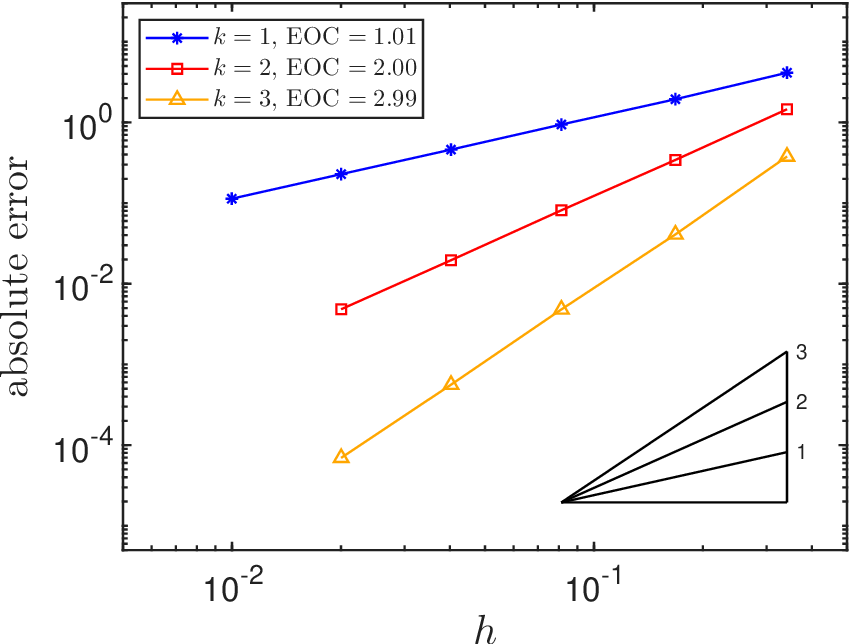}
		\caption{Voronoi mesh $\mathcal{T}_{h,\mathrm{2D}}^1$}
		\label{Figure=Velocity=H1Error=NCSFVEM=Voronoi}
	\end{subfigure}
	\hfill
	\begin{subfigure}[t]{0.49\textwidth}
		\centering
		\includegraphics[width=0.7\linewidth]{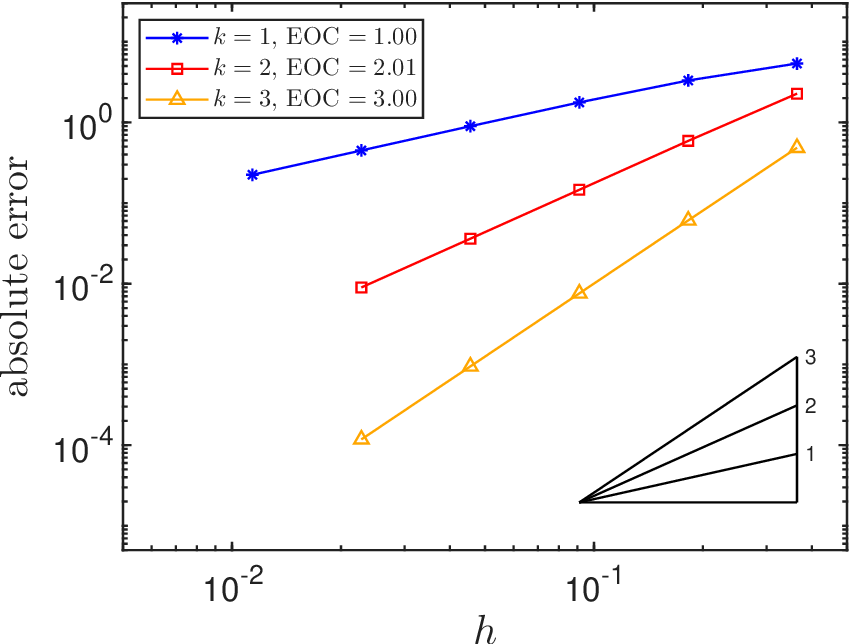}
		\caption{Nonconvex mesh $\mathcal{T}_{h,\mathrm{2D}}^2$}
		\label{Figure=Velocity=H1Error=NCSFVEM=Nonconvex}
	\end{subfigure}
	
	\begin{subfigure}[t]{0.49\textwidth}
		\centering
		\includegraphics[width=0.7\linewidth]{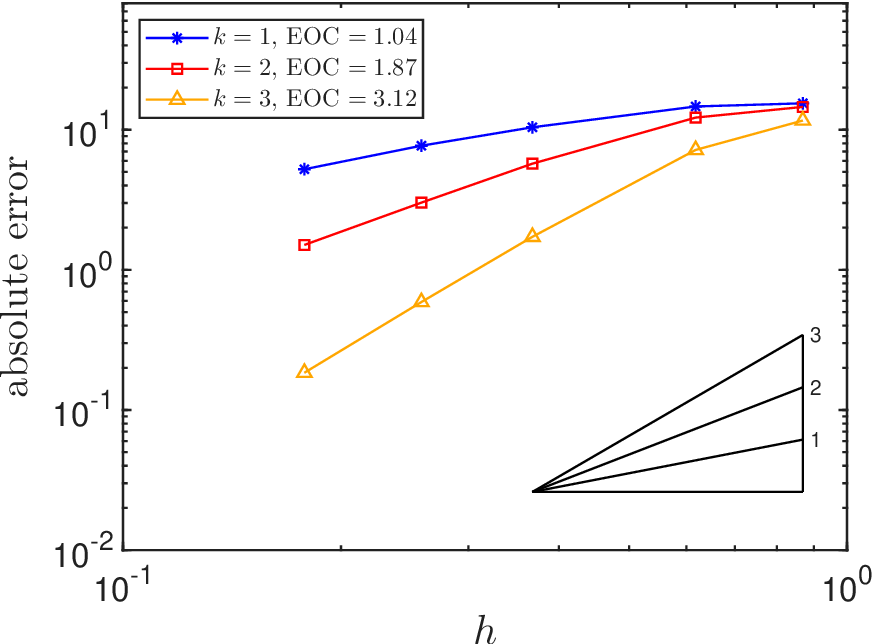}
		\caption{CVT mesh $\mathcal{T}_{h,\mathrm{3D}}^1$}
		\label{Figure=Velocity=H1Error=NCSFVEM=CVT}
	\end{subfigure}
	\hfill
	\begin{subfigure}[t]{0.49\textwidth}
		\centering
		\includegraphics[width=0.7\linewidth]{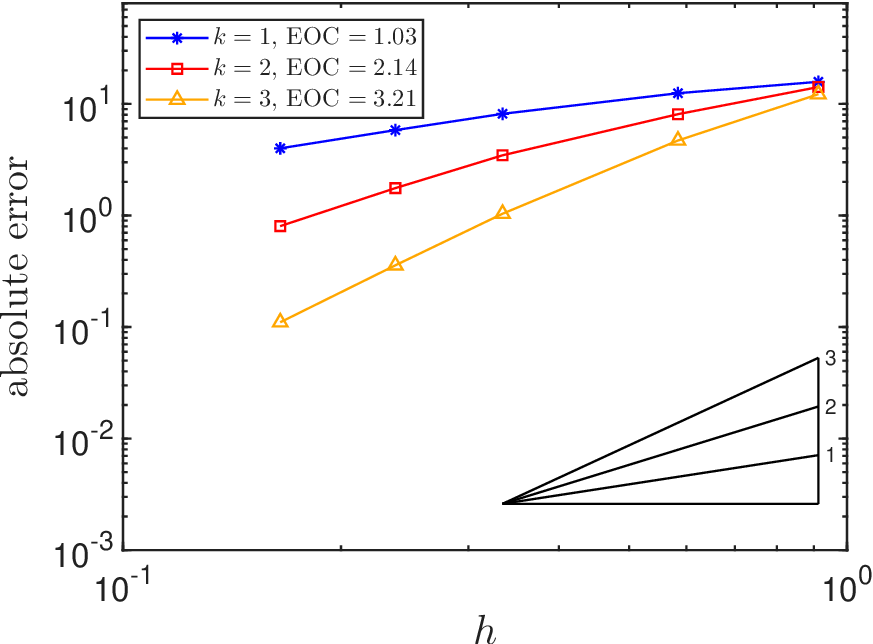}
		\caption{Prism mesh $\mathcal{T}_{h,\mathrm{3D}}^2$}
		\label{Figure=Velocity=H1Error=NCSFVEM=Prism}
	\end{subfigure}
	\caption{The velocity error $|\boldsymbol{u}-\widetilde J_k^h\boldsymbol{u}_h|_{1,h}$ of the nonconforming SFVEM with $k=1,2,3$.}
	\label{Figure=Velocity=H1Error=NCSFVEM}

	\par\medskip

	\begin{subfigure}[t]{0.49\textwidth}
		\centering
		\includegraphics[width=0.7\linewidth]{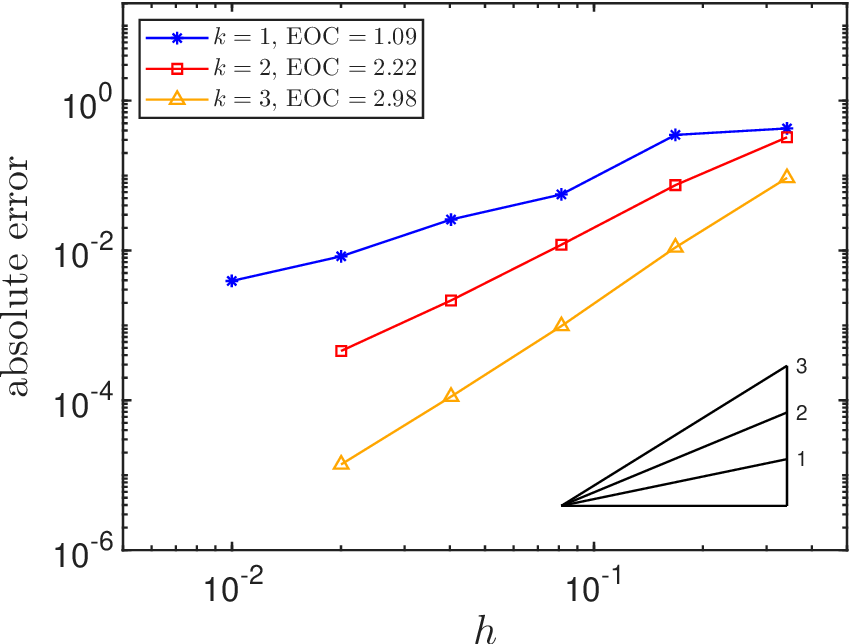}
		\caption{Voronoi mesh $\mathcal{T}_{h,\mathrm{2D}}^1$}
		\label{Figure=Pressure=L2Error=NCSFVEM=Voronoi}
	\end{subfigure}
	\hfill
	\begin{subfigure}[t]{0.49\textwidth}
		\centering
		\includegraphics[width=0.7\linewidth]{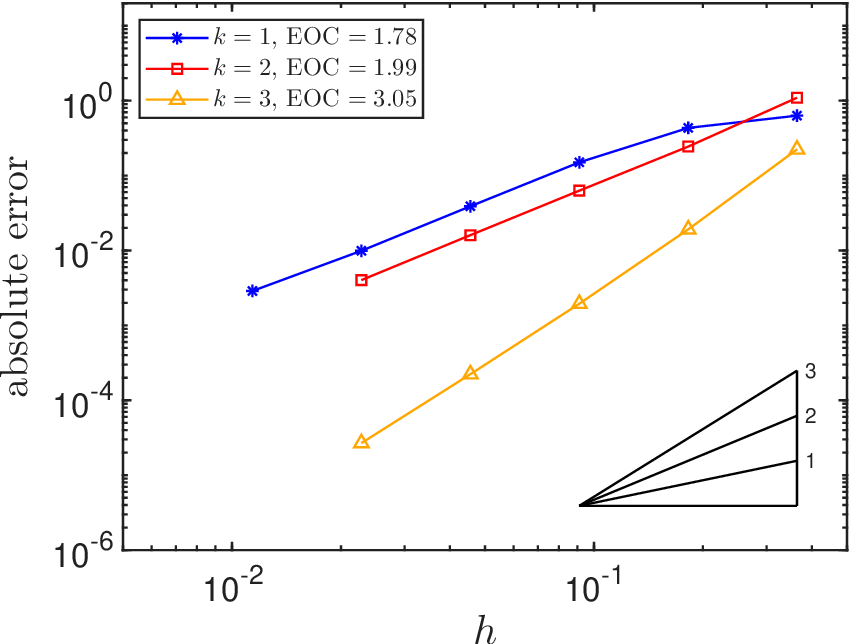}
		\caption{Nonconvex mesh $\mathcal{T}_{h,\mathrm{2D}}^2$}
		\label{Figure=Pressure=L2Error=NCSFVEM=Nonconvex}
	\end{subfigure}
	
	\begin{subfigure}[t]{0.49\textwidth}
		\centering
		\includegraphics[width=0.7\linewidth]{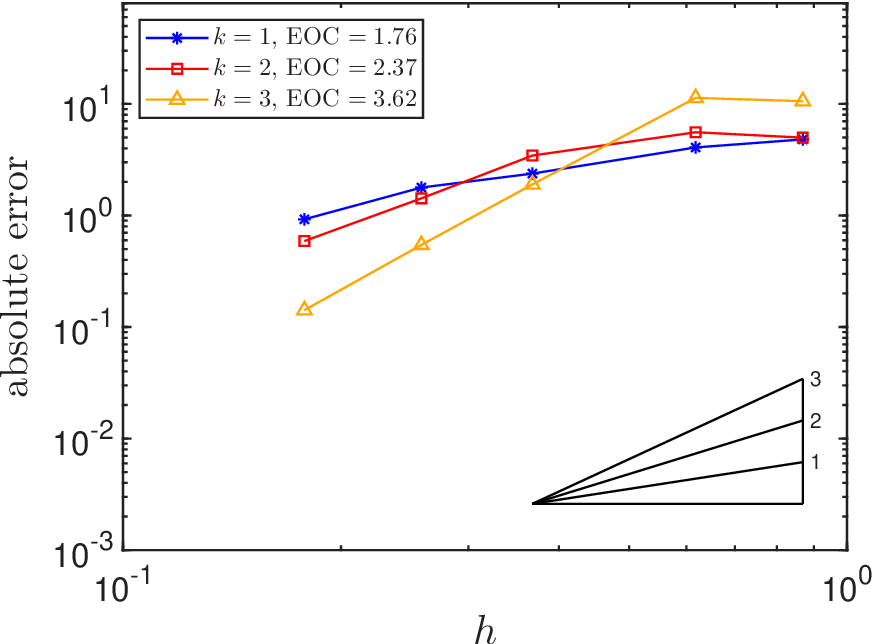}
		\caption{CVT mesh $\mathcal{T}_{h,\mathrm{3D}}^1$}
		\label{Figure=Pressure=L2Error=NCSFVEM=CVT}
	\end{subfigure}
	\hfill
	\begin{subfigure}[t]{0.49\textwidth}
		\centering
		\includegraphics[width=0.7\linewidth]{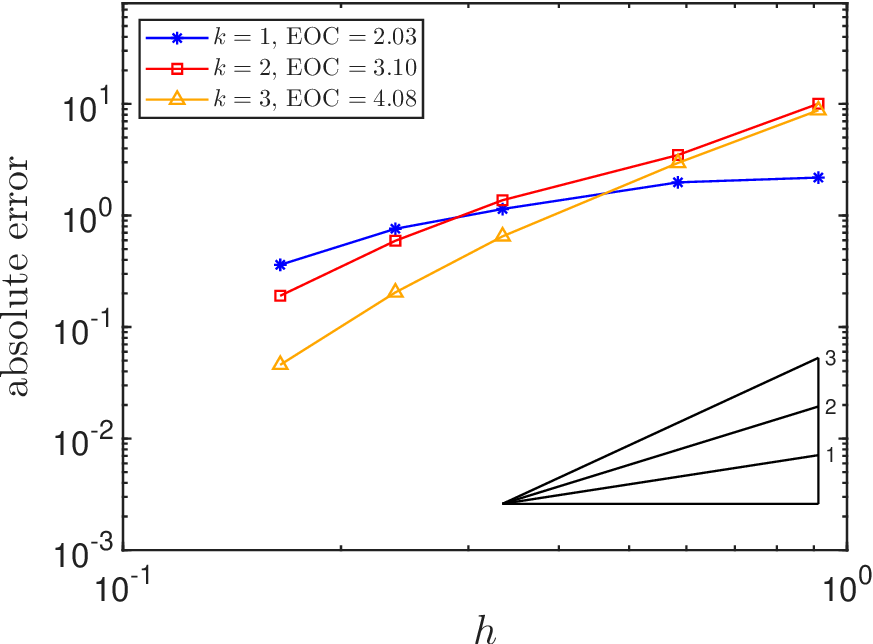}
		\caption{Prism mesh $\mathcal{T}_{h,\mathrm{3D}}^2$}
		\label{Figure=Pressure=L2Error=NCSFVEM=Prism}
	\end{subfigure}
	\caption{The pressure error $\|p-p_h\|_0$ of the nonconforming SFVEM with $k=1,2,3$.}
	\label{Figure=Pressure=L2Error=NCSFVEM}
\end{figure}

Figures \ref{Figure=Velocity=H1Error=C0SFVEM}--\ref{Figure=Pressure=L2Error=NCSFVEM} present the velocity and pressure errors for the conforming SFVEMs with $k=2,3$ and the nonconforming SFVEMs with $k=1,2,3$.
In each figure, panels (a) and (b) correspond to the two-dimensional Voronoi and nonconvex mesh sequences $\mathcal{T}_{h,\mathrm{2D}}^1$ and $\mathcal{T}_{h,\mathrm{2D}}^2$, while panels (c) and (d) correspond to the three-dimensional CVT and prism mesh sequences $\mathcal{T}_{h,\mathrm{3D}}^1$ and $\mathcal{T}_{h,\mathrm{3D}}^2$.
The discrete solution $(\bm{u}_h,p_h)$ is computed by solving the SFVEM scheme \eqref{StokesProblem=Discrete} with
\[
\langle \bm f_h,\bm w_h\rangle
:=(\bm f,\mathcal I_k^h\bm w_h),
\qquad \bm w_h\in\bm W_h,
\]
where $\mathcal I_k^h=\widetilde I_k^h$ for the conforming scheme and $\mathcal I_k^h=\widetilde J_k^h$ for the nonconforming scheme. The conforming velocity error is measured in the $H^1$ seminorm $|\bm u-\widetilde I_k^h\bm u_h|_1$, and the nonconforming velocity error is measured in the broken $H^1$ seminorm $|\bm u-\widetilde J_k^h\bm u_h|_{1,h}$. For both schemes, the pressure error is measured by $\|p-p_h\|_0$.
It is worth noting that for the conforming SFVEM, we restrict our tests to $k \ge 2$ to guarantee the discrete inf-sup condition, whereas the nonconforming formulation naturally accommodates the lowest-order case $k=1$.

For both the conforming and nonconforming schemes, the velocity and pressure errors in two and three dimensions exhibit the convergence behavior consistent with the theoretical $\mathcal O(h^k)$ estimates. The measured EOCs are close to the optimal convergence rate $k$ in most cases, with higher rates observed in some tests. The numerical results support the theoretical convergence estimates for the Stokes equations across the tested polynomial degrees.

\subsection{The lid-driven cavity problem}\label{Subsection=Cavity}
We consider the two-dimensional lid-driven cavity problem on the unit square $\Omega=(0,1)^2$ with zero body force; see \cite{2014L.Beirao-SINUMStreamVEFormulationforStokes}. The lid moves with velocity $(1,0)^{\mathsf T}$, and no-slip boundary conditions are imposed on the remaining walls. This problem describes a viscous recirculating flow driven by a moving wall.
For the discrete boundary data, the velocity is set to zero at the two upper corners. On each lid edge adjacent to a corner, it varies linearly from zero to $(1,0)^{\mathsf T}$. On the remaining lid edges, the velocity is $(1,0)^{\mathsf T}$.

\begin{figure}[H]
	\centering
	\begin{subfigure}[t]{0.32\textwidth}
		\centering
		\includegraphics[width=0.96\linewidth]{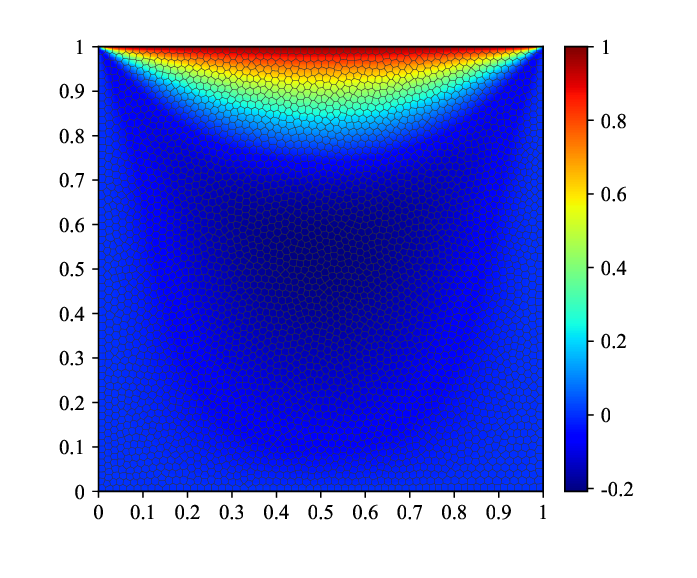}
		\caption{Horizontal velocity component.}
		\label{Figure=benchmark=ux}
	\end{subfigure}
	\hfill
	\begin{subfigure}[t]{0.32\textwidth}
		\centering
		\includegraphics[width=0.96\linewidth]{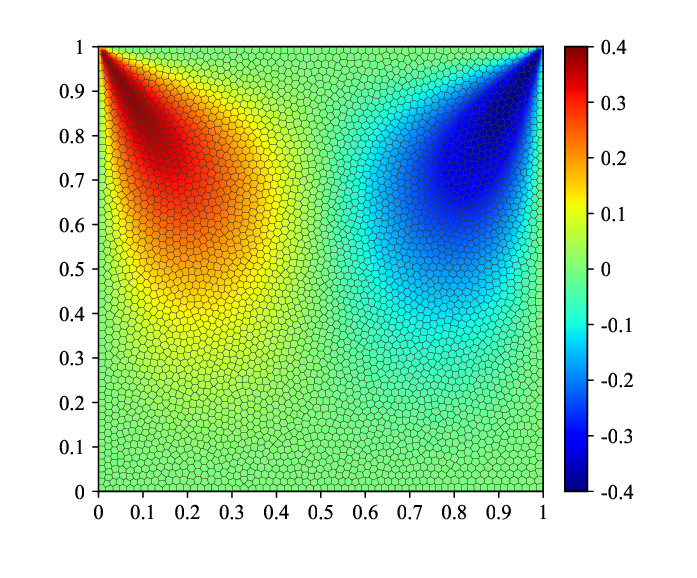}
		\caption{Vertical velocity component.}
		\label{Figure=benchmark=uy}
	\end{subfigure}
	\hfill
	\begin{subfigure}[t]{0.32\textwidth}
		\centering
		\includegraphics[width=0.96\linewidth]{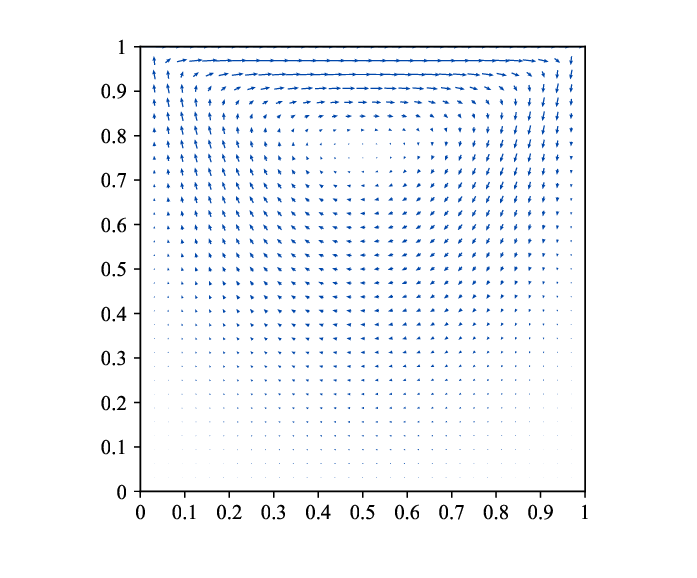}
		\caption{Velocity vector field.}
		\label{Figure=benchmark=velocity}
	\end{subfigure}
	\caption{Lid-driven cavity computation with the conforming SFVEM of degree $k=2$ on a $4096$-cell Voronoi mesh.}
	\label{Figure=benchmark}
\end{figure}

Figure~\ref{Figure=benchmark} shows the velocity components and vector field of $\Ikh\bm u_h$, computed with the conforming SFVEM of degree $k=2$ on a Voronoi mesh with $4096$ cells. The computed field exhibits a primary clockwise recirculation, with rightward motion near the lid, leftward return flow in the interior, upward motion on the left, and downward motion on the right. This flow pattern is qualitatively consistent with the results reported in \cite{2014L.Beirao-SINUMStreamVEFormulationforStokes}.

\subsection{Comparison with the standard conforming VEM}\label{Subsection=VEMComparison}

We compare the conforming SFVEM and the standard conforming VEM on rectangular meshes adapted to a boundary layer in $\Omega=(0,1)^2$. For $\epsilon>0$, define
\[
F_\epsilon(x)=(1-x)^2\left[x-\epsilon\left(1-e^{-x/\epsilon}\right)\right],\qquad G(y)=y^2(1-y)^2.
\]
The exact velocity and pressure are
\[
\bm u(x,y)=\operatorname{curl}\left(F_\epsilon(x)G(y)\right)=\begin{pmatrix}F_\epsilon(x)G'(y)\\-F_\epsilon'(x)G(y)\end{pmatrix},\qquad p_\epsilon(x,y)=\left(1-e^{-x/\epsilon}\right)\left(y-\frac12\right).
\]
The parameter $\epsilon$ determines the characteristic thickness of both the velocity and pressure boundary layers through the exponential factor $e^{-x/\epsilon}$. The characteristic spatial scales are $\epsilon$ in the $x$ direction and $1$ in the $y$ direction. We choose the mesh widths near $x=0$ to have the same ratio to their respective characteristic scales:
\[
h_{x,\min}=\epsilon h_y.
\]
Here, $h_{x,\min}$ is the width of the first column of cells adjacent to $x=0$, and $h_y$ is the uniform cell height. 

We use $N=64$ and define the mesh vertices $(x_i,y_j)$ by
\[
x_i=\begin{cases}\dfrac{i}{N},&\gamma=0,\\[2mm]\dfrac{e^{\gamma i/N}-1}{e^\gamma-1},&\gamma>0,\end{cases}\qquad y_j=\frac{j}{N},\qquad 0\le i,j\le N.
\]
The mesh consists of the rectangles $[x_i,x_{i+1}]\times[y_j,y_{j+1}]$, $0\le i,j<N$. We choose $\gamma$ so that $h_{x,\min}=\epsilon h_y$.

\begin{figure}[H]
	\centering
	\begin{subfigure}[t]{0.49\textwidth}
		\centering
		\includegraphics[width=0.6\linewidth]{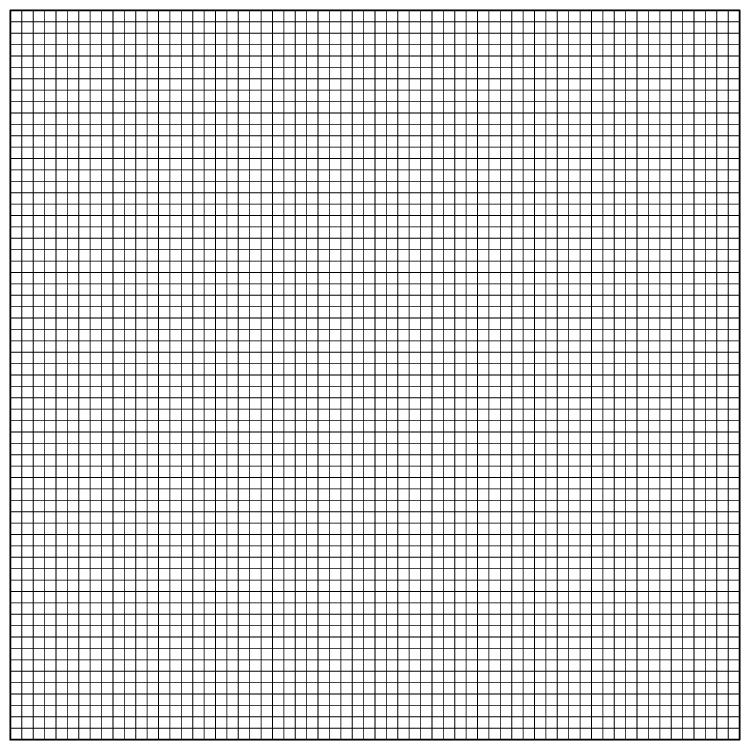}
		\caption{$\epsilon=1$, $\gamma=0$.}
		\label{figure=Mesh=AnisotropicRect=Eps1}
	\end{subfigure}
	\hfill
	\begin{subfigure}[t]{0.49\textwidth}
		\centering
		\includegraphics[width=0.6\linewidth]{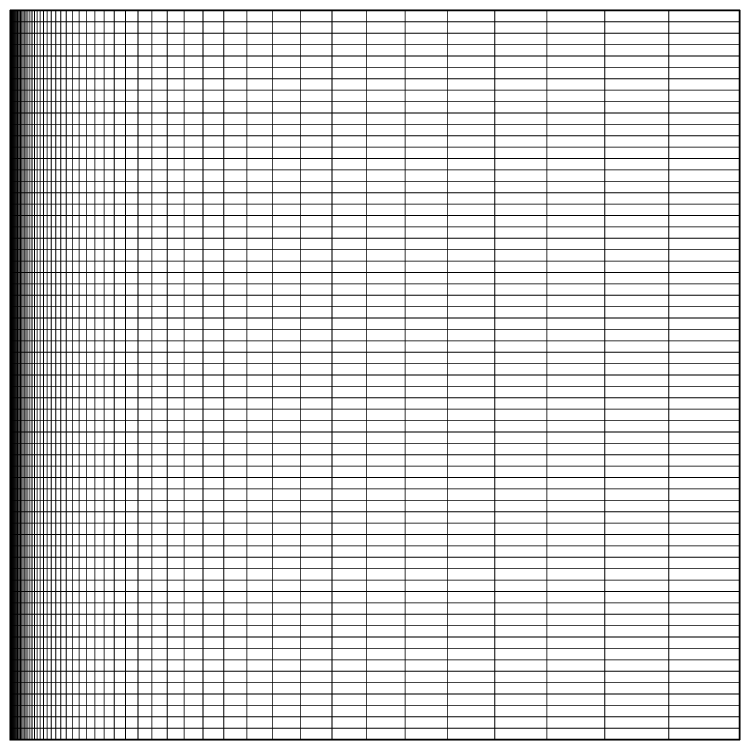}
		\caption{$\epsilon=10^{-2}$, $\gamma\approx6.54$.}
		\label{figure=Mesh=AnisotropicRect=Eps1e2}
	\end{subfigure}
	
	\begin{subfigure}[t]{0.49\textwidth}
		\centering
		\includegraphics[width=0.6\linewidth]{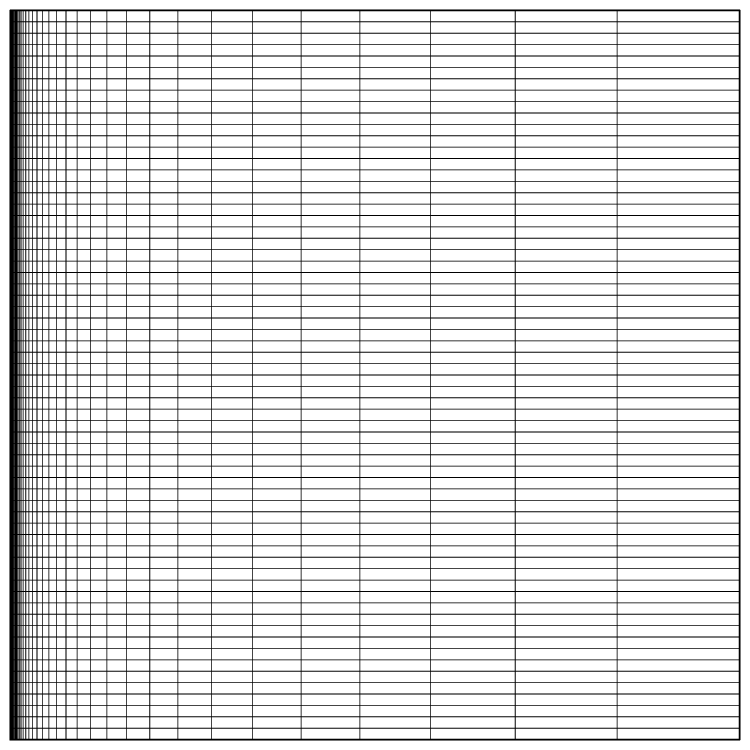}
		\caption{$\epsilon=10^{-4}$, $\gamma\approx11.77$.}
		\label{figure=Mesh=AnisotropicRect=Eps1e4}
	\end{subfigure}
	\hfill
	\begin{subfigure}[t]{0.49\textwidth}
		\centering
		\includegraphics[width=0.6\linewidth]{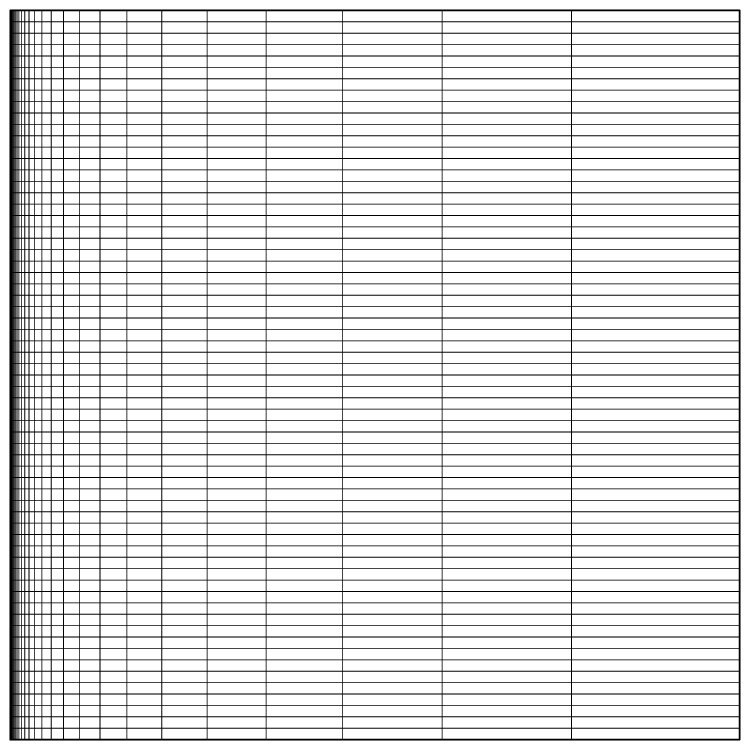}
		\caption{$\epsilon=10^{-6}$, $\gamma\approx16.77$.}
		\label{figure=Mesh=AnisotropicRect=Eps1e6}
	\end{subfigure}
	\caption{Boundary-layer-adapted rectangular meshes with $N=64$.}
	\label{figure=AnisotropicRectMeshes}
\end{figure}

For the standard conforming VEM, the local velocity bilinear form on a polygon $K$ is defined by
\begin{equation*}
	a_K^{\mathrm{VEM}}(\bm v_h,\bm w_h)=
	(\nabla\Pi_k^K\bm v_h,\nabla\Pi_k^K\bm w_h)_K
	+ S^K(\bm v_h-\Pi_k^K\bm v_h,\bm w_h-\Pi_k^K\bm w_h),
\end{equation*}
where $S^K:\bm W_k^c(K)\times \bm W_k^c(K)\to\mathbb{R}$ denotes the local dof--dof stabilization term defined by
\begin{equation*}
	S^K(\bm v_h,\bm w_h)=\bm\chi^K(\bm v_h)\cdot\bm\chi^K(\bm w_h),
\end{equation*}
with $\bm\chi^K(\bm v_h)$ denoting the vector of DoFs of VE function $\bm v_h$ on $K$. Note that here the stabilization parameter in the stabilization term is taken to be 1 as usual.
Let $\Pi_k^h$ and $Q_k^h$ denote the broken $H^1$- and $L^2$-projection operators onto the space of piecewise vector-valued polynomials of degree at most $k$, respectively. For the standard VEM, the right-hand side is discretized by $(\bm f,Q_k^h\bm v_h)$, whereas SFVEM uses $(\bm f,\mathcal I_k^h\bm v_h)$. 
Since VE functions are not explicitly known inside each element, the error of the VEM solution cannot generally be evaluated pointwise. To provide a consistent and fully computable criterion for comparing the two methods, we compute the same projection-based errors 
\begin{equation*} 
	E_{u,1}^{\mathrm{M}} = \left|\bm u-\Pi_k^h \bm u_h^{\mathrm{M}}\right|_{1,h}, \qquad 
	E_{u,0}^{\mathrm{M}} = \left\|\bm u-Q_k^h \bm u_h^{\mathrm{M}}\right\|_0,
	\qquad
	E_{p}^{\mathrm{M}} = \| p - p_h^{\mathrm{M}} \|_0,
	\qquad \mathrm{M}\in\{\mathrm{VEM},\mathrm{SFVEM}\}
\end{equation*} 
for the standard VEM and the SFVEM, respectively. 

Both methods use $k=2$ and the same rectangular mesh generated with $N=64$ and the corresponding stretching parameter $\gamma$ for each $\epsilon$. To quantify the accuracy difference between the two methods on the same mesh, we define the error ratios
\[
R_{u,1}(\epsilon)=\frac{E_{u,1}^{\mathrm{VEM}}(\epsilon)}{E_{u,1}^{\mathrm{SFVEM}}(\epsilon)},\qquad R_{u,0}(\epsilon)=\frac{E_{u,0}^{\mathrm{VEM}}(\epsilon)}{E_{u,0}^{\mathrm{SFVEM}}(\epsilon)},\qquad R_p(\epsilon)=\frac{E_p^{\mathrm{VEM}}(\epsilon)}{E_p^{\mathrm{SFVEM}}(\epsilon)}.
\]
A ratio greater than $1$ indicates a smaller error for SFVEM.

\begin{table}[ht]
	\centering
	\caption{Errors and VEM-to-SFVEM error ratios on anisotropic rectangular meshes with $N=64$ and $k=2$.}\label{Table=AnisotropicBoundaryLayer}
	\resizebox{\textwidth}{!}{%
		\begin{tabular}{c|ccc|ccc|ccc}
			\hline
			$\epsilon$ & $E_{u,1}^{\mathrm{VEM}}$ & $E_{u,1}^{\mathrm{SFVEM}}$ & $R_{u,1}$ & $E_{u,0}^{\mathrm{VEM}}$ & $E_{u,0}^{\mathrm{SFVEM}}$ & $R_{u,0}$ & $E_p^{\mathrm{VEM}}$ & $E_p^{\mathrm{SFVEM}}$ & $R_p$\\
			\hline
			$1$ & $1.85222\mathrm{e}{-5}$ & $1.85221\mathrm{e}{-5}$ & $1.0000$ & $3.54750\mathrm{e}{-8}$ & $3.54788\mathrm{e}{-8}$ & $0.9999$ & $1.37425\mathrm{e}{-5}$ & $1.37425\mathrm{e}{-5}$ & $1.0000$\\
			$10^{-2}$ & $4.10330\mathrm{e}{-4}$ & $3.74564\mathrm{e}{-4}$ & $1.0955$ & $1.91948\mathrm{e}{-6}$ & $1.83163\mathrm{e}{-6}$ & $1.0480$ & $1.12236\mathrm{e}{-4}$ & $1.25698\mathrm{e}{-4}$ & $0.8929$\\
			$10^{-4}$ & $1.81402\mathrm{e}{+0}$ & $4.74165\mathrm{e}{-3}$ & $382.57$ & $5.02160\mathrm{e}{-2}$ & $1.57309\mathrm{e}{-5}$ & $3192.19$ & $1.09331\mathrm{e}{+1}$ & $2.84063\mathrm{e}{+0}$ & $3.8488$\\
			$10^{-6}$ & $1.17650\mathrm{e}{+2}$ & $1.14841\mathrm{e}{-1}$ & $1024.46$ & $4.74964\mathrm{e}{+3}$ & $7.52492\mathrm{e}{-5}$ & $6.31\mathrm{e}{+7}$ & $1.71666\mathrm{e}{+4}$ & $1.57286\mathrm{e}{+3}$ & $10.9143$\\
			\hline
	\end{tabular}}
\end{table}

The reported runtime is averaged over five runs using one computational thread. Assembly includes local subtriangulation and reconstruction, and solution includes matrix factorization and the linear solve.

\begin{table}[ht]
	\centering
	\caption{Assembly, solution, and total times (in seconds) with $N=64$ and $k=2$.}\label{Table=AnisotropicBoundaryLayerTime}
	\begin{tabular}{c|cc|cc|cc}
		\hline
		$\epsilon$ & \multicolumn{2}{c|}{Assembly} & \multicolumn{2}{c|}{Solution} & \multicolumn{2}{c}{Total}\\
		\cline{2-7}
		& VEM & SFVEM & VEM & SFVEM & VEM & SFVEM\\
		\hline
		$1$ & $1.597$ & $1.975$ & $0.606$ & $0.602$ & $2.204$ & $2.577$\\
		$10^{-2}$ & $1.580$ & $2.014$ & $0.709$ & $0.703$ & $2.289$ & $2.717$\\
		$10^{-4}$ & $1.594$ & $1.990$ & $0.728$ & $0.716$ & $2.322$ & $2.706$\\
		$10^{-6}$ & $1.645$ & $2.030$ & $0.747$ & $0.709$ & $2.392$ & $2.739$\\
		\hline
	\end{tabular}
\end{table}

Table~\ref{Table=AnisotropicBoundaryLayer} demonstrates a substantial accuracy advantage of SFVEM on the strongly anisotropic meshes. For $\epsilon=10^{-4}$, the velocity error ratios are $R_{u,1}\approx382.57$ and $R_{u,0}\approx3192.19$. For $\epsilon=10^{-6}$, these ratios increase to approximately $1024.46$ and $6.31\times10^7$, respectively. Thus, SFVEM produces substantially smaller velocity errors with the same global DoFs. The two methods have nearly identical accuracy for $\epsilon=1$, while the velocity improvement is moderate for $\epsilon=10^{-2}$.
The pressure results also favor SFVEM in the two most anisotropic cases, with $R_p\approx3.85$ and $10.91$ for $\epsilon=10^{-4}$ and $10^{-6}$, respectively. Although its pressure error is slightly larger for $\epsilon=10^{-2}$ and the absolute pressure errors remain large for the thinnest layers, SFVEM substantially reduces both velocity and pressure errors in the most demanding comparisons. Table~\ref{Table=AnisotropicBoundaryLayerTime} shows that the two methods have comparable solution times, whereas SFVEM requires slightly more assembly time and therefore exhibits a higher total computational time across all four test cases.

A structural advantage of SFVEM is that the first bilinear form is evaluated using the gradients of explicitly reconstructed functions on the simplicial submesh. The directional cell geometry therefore enters directly through the gradients and the integration measure, without introducing an artificial stabilization term or a stabilization coefficient. 
The standard VEM uses a dof--dof stabilization with coefficient $1$, without explicit weighting of the directional cell scales. On highly stretched cells, the stabilization with a fixed coefficient may not adequately account for the different scales in the two coordinate directions, which may reduce accuracy.

The observed accuracy gains are consistent with this difference in the construction of the discrete energy. On the tested meshes, SFVEM achieves substantially smaller velocity errors with the same global DoFs, while its reconstruction-based formulation avoids the choice and tuning of a stabilization coefficient.

\section{Conclusion}\label{Section=7}
In this paper, we have developed a unified interpolation-based framework for conforming and nonconforming SFVEMs for the Stokes equations on general polytopal meshes. Within this framework, computable Lagrange FE interpolants are constructed on local simplicial subdivisions of the polytopal elements for conforming and nonconforming virtual elements, which are used to replace VE functions in the diffusion and load terms. We have established optimal velocity and pressure error estimates for the proposed SFVEMs. Numerical experiments confirm the predicted convergence rates of SFVEMs and reproduce the expected flow pattern for the lid-driven cavity problem. Besides, by solving a boundary-layer problem, we show that the SFVEM achieves higher accuracy than the standard VEM with dof--dof stabilization on anisotropic meshes.

\section*{Acknowledgments}
The work was supported by National Natural Science Foundation of China (Nos. 12371411, 12301500). The author Jikun Zhao was funded by Training Program for Young Backbone Teachers in Higher Education Institutions of Henan Province (No. 2025GGJS005). The author Bei Zhang was funded by Cultivation Program for Young Backbone Teachers in Henan University of Technology. We would like to thank the anonymous reviewers, whose comments and suggestions greatly improved and enriched our work.

\bibliography{ReferencesForPaper}  

\end{document}